\documentclass[11pt,reqno]{amsart}
\usepackage[a4paper,left=2.5cm,right=2.5cm,top=2cm,bottom=2cm]{geometry}
\usepackage{amsfonts}
\usepackage{amscd}
\usepackage{amssymb}
\usepackage{amsmath} 
\usepackage{mathrsfs}
\usepackage{dsfont}
\usepackage{enumerate}
\usepackage{xcolor}
\usepackage{ulem}
\usepackage{float} % To use [H]
\usepackage[pdftex]{graphicx}
\allowdisplaybreaks
\usepackage{mathtools}
\mathtoolsset{showonlyrefs}
\usepackage[most]{tcolorbox}
\usepackage[font=small,labelfont=bf]{caption}
\usepackage{soul}
\usepackage{esint}
\usepackage{hyperref}

\theoremstyle{plain}
\newtheorem{theorem}{Theorem}[section]

\newtheorem{corollary}[theorem]{Corollary}

\newtheorem{lemma}[theorem]{Lemma}
\newtheorem*{problem*}{Problem}
\newtheorem{problem}{Problem}
\newtheorem{proposition}[theorem]{Proposition}

\newtheorem*{theorem*}{Theorem}
\usepackage{mathtools}

\theoremstyle{definition}

\newtheorem{remark}[theorem]{Remark}

\newcommand{\rr}[1]{\mathbb{R}^{#1}}
\newcommand{\inn}{\textnormal{in}\ }
\newcommand{\onn}{\textnormal{on}\ }
\newcommand{\norm}[2]{\left|\left| #1 \right| \right|_{#2}}
\newcommand{\sss}{\mathbb{S}}

\newcommand{\pder}[2]{\frac{\partial #1}{\partial #2}}
\newcommand{\dint}{\textnormal{d}}

\newcommand{\andd}{\textnormal{and}}

\newcommand{\dvol}{\ \textnormal{dv}}

\usepackage[english]{babel}

\usepackage{amsmath}
\usepackage{graphicx}
\usepackage{soul}
\usepackage{url}

\title[]{Symmetry breaking in a two-time\\ overdetermined problem for the \\Dirichlet temperature in Euclidean space}
\author{Andrea Bisterzo, Lorenzo Cavallina and Andrea Pinamonti}
\date{}

\address{Andrea Bisterzo
  \newline \indent Centro di Ricerca Matematica Ennio De Giorgi
  \newline \indent
  Scuola Normale Superiore di Pisa
\newline\indent Piazza dei Cavalieri 3, 56126, Pisa, Italy.}
\email{andrea.bisterzo@sns.it}

\address{Lorenzo Cavallina
  \newline \indent Mathematical Institute
  \newline \indent
  Tohoku University
\newline\indent Aoba-ku, Sendai 980-8578, Japan.}
\email{cavallina.lorenzo.e6@tohoku.ac.jp}

\address{Andrea Pinamonti
  \newline \indent Dipartimento di Matematica, 
  \newline \indent Universit\`a di Trento
\newline\indent Via Sommarive, 14, 38123 Povo, Italy.}
\email{andrea.pinamonti@unitn.it}

\begin{document}

\maketitle
\begin{abstract}
 We investigate a parabolic overdetermined problem for the Dirichlet heat flow in Euclidean space, where a linear combination of the normal derivatives at two distinct times is prescribed to be constant on the boundary. Unlike the classical constant flow property, which forces the domain to be a geodesic ball, we show that this two-time boundary condition is strictly weaker and does not yield geometric rigidity. Specifically, we construct countably many one-parameter families of $C^{2,\alpha}$ and simply connected non-spherical domains supporting solutions to this two-time overdetermined problem. The proof relies on the Crandall--Rabinowitz bifurcation theorem applied to the perturbed boundary operator.
\end{abstract}
%\tableofcontents

%%%%%%%%%%%%%%%%%%%%%%%%%%%%%%%%%%%%%%%%%%%%%%%%%%%%%%%%%%%%%%%%%%%%%%%%%%%%%%%%
%%%%%%%%%%%%%%%%%%%%%%%%%%%%%%%%%%%%%%%%%%%%%%%%%%%%%%%%%%%%%%%%%%%%%%%%%%%%%%%%
%%%%%%%%%%%%%%%%%%%%%%%%%%%%%%%%%%%%%%%%%%%%%%%%%%%%%%%%%%%%%%%%%%%%%%%%%%%%%%%%
%%%%%%%%%%%%%%%%%%%%%%%%%%%%%%%%%%%%%%%%%%%%%%%%%%%%%%%%%%%%%%%%%%%%%%%%%%%%%%%%
%%%%%%%%%%%%%%%%%%%%%%%%%%%%%%%%%%%%%%%%%%%%%%%%%%%%%%%%%%%%%%%%%%%%%%%%%%%%%%%%

\section{Introduction}

Let $\Omega \subset \mathbb{R}^N$ ($N \ge 2$) be a smooth domain, and let $\Delta=\Delta^{\mathbb{R}^N}:=\sum_{i=1}^N \frac{\partial^2}{\partial x_i^2}$ denote the standard negative semi-definite Laplacian. The \emph{Dirichlet temperature} of $\Omega$ is defined as the solution $u : [0,+\infty) \times \overline{\Omega} \to \mathbb{R}$ to the Cauchy--Dirichlet problem
\begin{equation}\label{Eq_DirichletTemperatur}
    \begin{cases}
        \left(\pder{}{t} - \Delta \right) u = 0 & \inn (0,+\infty) \times \Omega \\
        u = 1 & \onn \{0\} \times \Omega \\
        u = 0 & \onn (0,+\infty) \times \partial\Omega.
    \end{cases}
\end{equation}
More generally, this definition extends to any smooth domain in a Riemannian manifold $(M,g)$, replacing $\Delta$ with the Laplace--Beltrami operator $\Delta^g$.

The geometric rigidity of the overdetermined heat equation has been extensively studied in the literature. Under overdetermined Dirichlet boundary conditions, Magnanini and Sakaguchi's ``Matzoh ball soup'' theorem \cite{MagnaniniSakaguchi2002} showed that a single internal stationary isothermic surface forces the conductor to be a Euclidean ball. This rigidity property was later extended to uniformly dense domains \cite{MagnaniniPrajapatSakaguchi2006} and to unbounded domains \cite{MagnaniniSakaguchi2007}. Furthermore, stationary isothermic surfaces were used to characterize hyperplanes in $\mathbb{R}^N$ (see \cite{MagnaniniSakaguchi2010}) and to provide a complete geometric classification of unbounded domains with connected boundary in $\mathbb{R}^3$ (see \cite{MagnaniniPeraltaSakaguchi2016}).

In the same direction, we also have to mention \cite{BSa26}, by the first author together with A. Savo. Here the authors considered the (global) Cauchy temperature associated with a domain $\Omega$ in a 3-dimensional space-form, subject to an overdetermined Dirichlet boundary condition, and proved that $\partial\Omega$ is a ruled minimal surface. One of the key tools used by the authors is the asymptotic expansion of the heat flow established by Savo in \cite{Sa04} (and generalized in \cite{BSa26} to the setting of noncompact domains). In particular, the normal derivative of the Dirichlet temperature admits, as $t \to 0^+$, an asymptotic expansion in powers of $\sqrt{t}$ whose coefficients are local geometric invariants of the boundary. Beyond the leading singular term of order $t^{-1/2}$, the first regular coefficient involves the mean curvature of the boundary, while higher-order coefficients incorporate further curvature invariants. Short-time heat asymptotics thus provide a direct mechanism for recovering boundary geometry from parabolic data.

These asymptotic expansions bridge parabolic PDE theory and geometric rigidity. A particularly natural condition in this setting is the \emph{constant flow property}. We say that a domain $\Omega$ has the constant flow property if the normal derivative of its Dirichlet temperature is constant along the boundary at each positive time, meaning that there exists a function $b : (0,+\infty) \to \mathbb{R}$ such that
\begin{equation}\label{constant_flow_intro}
    \frac{\partial u}{\partial \nu}(t,\cdot) = b(t) \quad \text{on } (0,+\infty) \times \partial\Omega.
\end{equation}
This condition yields a parabolic overdetermined problem, in close analogy with classical elliptic overdetermined problems such as Serrin's symmetry theorem \cite{Ser71}. The constant flow property was systematically investigated by Savo in \cite{Sa16,Sa18}. For bounded smooth domains of analytic manifolds, it is equivalent to an isoparametric structure: the boundary is a leaf of an isoparametric foliation, or equivalently, the domain is an isoparametric tube. We also refer to \cite{Sa21} for a variational perspective in terms of heat content.

Thus, the Dirichlet temperature encodes rich geometric information about the underlying domain and its ambient manifold, which is strongly reflected in the behavior of the heat flow and the temperature itself. The intimate link between heat-flow constancy and isoparametric geometry is already apparent from the behavior of the Dirichlet temperature, as summarized in the following proposition, whose proof is sketched in Appendix~\ref{sec_Appendix_0}.

\begin{proposition}[Radiality in isoparametric domains]
\label{prop_radiality_isoparametric}
Let $(M,g)$ be a stochastically complete Riemannian manifold, and let $\Omega \subset M$ be an isoparametric domain with foliation
\begin{align}
    \overline{\Omega} = \sqcup_{r \in I} \Sigma_r.
\end{align}
If $\Omega$ is homogeneous (in the sense that regular leaves are all orbits of a transitive action of the same subgroup $G \le \operatorname{Isom}(M,g)$) or if the leaves $\Sigma_r$ are compact, then the Dirichlet temperature of $\Omega$ is constant along each leaf $\Sigma_r$. Consequently, in both cases, if the boundary is connected, then $\Omega$ possesses the constant flow property.
\end{proposition}

Proposition~\ref{prop_radiality_isoparametric} shows that compact isoparametric domains naturally enjoy the constant flow property. Conversely, for bounded domains of analytic manifolds, the constant flow property forces the boundary to be isoparametric \cite{Sa16,Sa18}. 

In Euclidean space, this geometric rigidity becomes exceptionally strong. By the classical classification of Levi-Civita \cite{LC37} and Segre \cite{Se38}, any connected compact isoparametric hypersurface in $\mathbb{R}^N$ is a round sphere. Thus, among bounded, simply connected Euclidean domains, balls are the only domains with the constant flow property.

This picture was recently sharpened by Cavallina and Pinamonti \cite{CP26}, who studied a discrete-time variant of this overdetermined problem, requiring the constant flow condition
\begin{equation}
    \pder{u}{\nu}(t_n,\cdot) = b_n \quad \onn \partial\Omega
\end{equation}
to hold only at countably many times $\{t_n\}_{n \in \mathbb{N}}$. Under suitable regularity assumptions, they proved that this discrete-time overdetermination still characterizes Euclidean balls. We stress that in \cite{CP26} two distinct rigidity mechanisms emerge depending on how the sequence of times accumulates: accumulation at a positive time provides spectral information on the Dirichlet Laplacian; whereas accumulation at $t=0$ extracts boundary geometry from the short-time heat asymptotics of \cite{Sa04}.

Since prescribing the constant-flow condition at countably many times still forces spherical symmetry, a fundamental question arises: \emph{how much overdetermination in time is truly required for geometric rigidity?} While continuous or discrete constant flow properties demand spatial constancy at uncountably or countably many times, one may ask whether rigidity persists when spatial constancy is replaced by a linear relation between the heat fluxes at just \emph{two} distinct times. Specifically, given $t_2 > t_1 > 0$ and $\gamma \in \mathbb{R}$, we consider the boundary condition
\begin{equation}\label{two_times_condition_intro}
    \pder{u}{\nu}(t_1,\cdot) - \gamma \, \pder{u}{\nu}(t_2,\cdot) = c \quad \onn \partial\Omega
\end{equation}
for some constant $c \in \mathbb{R}$. This condition is strictly weaker than the constant flow property, as neither $\partial_\nu u(t_1,\cdot)$ nor $\partial_\nu u(t_2,\cdot)$ is required to be individually constant along $\partial\Omega$.

In this paper, we address this question by investigating the following problem.

\begin{problem}\label{Problema}
Let $\Omega \subset \mathbb{R}^N$ be a smooth domain supporting a solution to
\begin{align}\label{Eq_Problema}
    \begin{cases}
        \left(\pder{}{t} - \Delta\right) u = 0 & in\ (0,+\infty) \times \Omega \\
        u = 1 & on\ \{0\} \times \Omega \\
        u = 0 & on\ (0,+\infty) \times \partial\Omega \\
        \pder{u}{\nu}(t_1,\cdot) - \gamma \pder{u}{\nu}(t_2,\cdot) = c & on\ \partial\Omega,
    \end{cases}
\end{align}
where $t_2 > t_1 > 0$ and $\gamma, c \in \mathbb{R}$. Does the existence of a solution to \eqref{Eq_Problema} imply geometric rigidity on $\Omega$?
\end{problem}

Any domain with the constant flow property trivially satisfies \eqref{two_times_condition_intro} for all $t_1, t_2 > 0$ and $\gamma \in \mathbb{R}$, so geodesic balls automatically yield solutions to Problem \ref{Problema}. The main open question is whether non-trivial solutions exist - that is, domains satisfying \eqref{Eq_Problema} that are not balls.

Our main result answers Problem \ref{Problema} in the negative, providing countably many families of one-parameter connected, simply connected, non-spherical domains satisfying \eqref{Eq_Problema}. The construction originates from a Euclidean ball and exploits a bifurcation mechanism associated with the two-time boundary operator.

\begin{theorem}\label{Thm_Main}
For every $m \ge 1$, there exists a one-parameter family $s\mapsto \mathcal{F}_m(s)$ of connected, simply connected, $C^{2,\alpha}$-domains that are not isometric to a Euclidean ball for $s\neq 0$, and each of them supports a solution to \eqref{Eq_Problema} for suitable constants $c, \gamma \in \mathbb{R}$ depending on $m$.
\end{theorem}

The proof combines short-time Dirichlet heat asymptotics with the spectral decomposition of the Laplacian on the sphere. The short-time asymptotics identify the leading geometric contribution to the linearized boundary operator, while the spectral decomposition provides an explicit description of its action on spherical harmonics. We then select the times to obtain a one-dimensional kernel and verify the Fredholm and transversality conditions required by the following Crandall--Rabinowitz bifurcation theorem (see \cite{CR71, FMW18}). We stress that the resulting branch consists of genuinely non-spherical domains.

\begin{theorem}[Crandall--Rabinowitz]\label{Thm_CRBifurcation}
Let $(X,\norm{\cdot}{X})$ and $(Y,\norm{\cdot}{Y})$ be two Banach spaces, $\mathcal{O}\subset \rr{} \times X$ an open set and $I\subset \rr{}$ an open interval so that $I\times \{0\}\subset \mathcal{O}$. Denote by $(\gamma,\psi)$ the elements of $ \rr{} \times X$. Consider $G\in C^2(\mathcal{O};Y)$ and suppose there exist $\gamma_*\in I$ and $w_*\in X\setminus\{0\}$ so that
\begin{enumerate}
\item $G(\gamma,0)=0$ for all $\gamma \in I$;
\item $\textnormal{ker}(D_\psi G(\gamma_*,0))=\textnormal{Span}_\rr{}\{w_*\}$;
\item $\textnormal{codim}(\textnormal{Im}(D_\psi G(\gamma_*,0)))=1$;
\item $D_\gamma D_\psi G(\gamma_*,0)(w_*) \notin \textnormal{Im}(D_\psi G(\gamma_*,0))$.
\end{enumerate}
Then, for any closed complement $\mathcal{C}$ of the space $\textnormal{Span}_{\rr{}} \{w_*\}$ in $X$ there exists a $C^1$ curve
\begin{align}
(-\epsilon,\epsilon) & \to \left(\rr{} \times \mathcal{C}\right)\cap \mathcal{O}\\
s & \mapsto (\gamma(s),w(s))
\end{align}
such that
\begin{enumerate}
\item $\gamma(0)=\gamma_*$ and $w(0)=0$;
\item $(\gamma(s),s(w_*+w(s))) \in \mathcal{O}$ and $\gamma(s) \in I$;
\item $G\Big(\gamma(s), s(w_*+w(s))\Big)=0$;
\item there exists a neighborhood of $(\gamma_*,0)$ in $\rr{} \times X$ where every solution to $G(\gamma,\psi)=0$ is either in $\left\{\Big(\gamma(s), s(w_*+w(s))\Big)\ :\ s\in (-\epsilon,\epsilon)\right\}$ or in  $\rr{}\times \{0\}$.
\end{enumerate}
\end{theorem}

\bigskip

\noindent \textbf{Structure of the paper.} The paper is organized as follows. Section \ref{sec:setting} introduces the geometrical setting, the radial perturbations of Euclidean balls, and studies the linearization of the parabolic Dirichlet-to-Neumann operator $H$. Section \ref{sec:linearization} introduces the linearization of the boundary operator associated with Problem \ref{Problema} and to study its spectral properties. In Section \ref{sec_bifurcation}, we introduce the functional setting, and we establish the transversality condition, allowing us to apply the Crandall--Rabinowitz theorem and to prove Theorem \ref{Thm_Main}. Finally, Appendices \ref{sec_Appendix_0}, \ref{Sec_proof of: Lem_regularity temperature and flow} and \ref{sec_Appendix_1} treat the technical and regularity results used throughout the paper.\\

\noindent \textbf{Acknowledgements}.
Andrea Bisterzo and Andrea Pinamonti are members of the Istituto Nazionale di Alta Matematica (INdAM), Gruppo Nazionale per l'Analisi Matematica, la Probabilit\`a e le loro Applicazioni (GNAMPA). Andrea Bisterzo acknowledges the support by the ``Centro di Ricerca Matematica Ennio De Giorgi''. Lorenzo Cavallina was partially supported by JSPS KAKENHI Grant Numbers JP22K13935, JP26K17010, and JP21KK0044. Andrea Pinamonti is supported by the University of Trento and by the GNAMPA project ``Variational, Geometric, and Analytic Perspectives on Regularity'' CUP E53C25002010001.\\

\noindent\textbf{AI usage disclosure}. ChatGPT was used interactively in the preparation and
revision of this manuscript. The authors independently reviewed and revised all mathematical statements, proofs, and exposition and takes full responsibility for
the final manuscript.

%%%%%%%%%%%%%%%%%%%%%%%%%%%%%%%%%%%%%%%%%%%%%%%%%%%%%%%%%%%%%%%%%%%%%%%%%%%%%%%%
%%%%%%%%%%%%%%%%%%%%%%%%%%%%%%%%%%%%%%%%%%%%%%%%%%%%%%%%%%%%%%%%%%%%%%%%%%%%%%%%
%%%%%%%%%%%%%%%%%%%%%%%%%%%%%%%%%%%%%%%%%%%%%%%%%%%%%%%%%%%%%%%%%%%%%%%%%%%%%%%%
%%%%%%%%%%%%%%%%%%%%%%%%%%%%%%%%%%%%%%%%%%%%%%%%%%%%%%%%%%%%%%%%%%%%%%%%%%%%%%%%
%%%%%%%%%%%%%%%%%%%%%%%%%%%%%%%%%%%%%%%%%%%%%%%%%%%%%%%%%%%%%%%%%%%%%%%%%%%%%%%%
%%%%%%%%%%%%%%%%%%%%%%%%%%%%%%%%%%%%%%%%%%%%%%%%%%%%%%%%%%%%%%%%%%%%%%%%%%%%%%%%
%%%%%%%%%%%%%%%%%%%%%%%%%%%%%%%%%%%%%%%%%%%%%%%%%%%%%%%%%%%%%%%%%%%%%%%%%%%%%%%%

\section{Setting and operator $H$}\label{sec:setting}

\subsection{Notation and preliminaries}
Let $B:=B_1(0)\subset \rr{N}$ be the Euclidean ball of radius $1$ centered at $0$. Given a smooth function $\phi:\sss^{N-1}\to (-1,+\infty)$, we define the following domains
\begin{align}
    &B_{\phi}:=\left\{x\in \rr{N}\setminus\{0\}\ :\ |x|< 1+\phi \left(\frac{x}{|x|}\right)\right\}\cup \{0\}
\end{align}
and
\begin{align}
    &\Omega_{\phi}:=\left\{(r,\xi)\in [0,+\infty)\times \sss^{N-1}\ :\ r \in \left[0, 1+\phi(\xi)\right)\right\}/\sim,
\end{align}
where $\sim$ identifies $\{0\}\times \sss^{N-1}$ with a single point $o$. Moreover, we denote $\Omega:=\Omega_{0}$. The following map defines a diffeomorphism
\begin{align}
    \Upsilon:\Omega_{\phi} &\to B_{\phi}\\
    (r,\xi)&\mapsto r\xi
\end{align}
and hence induces an isometry
\begin{align}
    \Upsilon:\left(\Omega_{\phi},g:=\Upsilon^*g^{\rr{N}}=\dint r^2 + r^2 g^{\sss^{N-1}}\right)\to \left(B_{\phi},g^{\rr{N}}\right).
\end{align}
Next, fixed any non-decreasing smooth function $\chi:[0,1]\to[0,1]$ such that $\chi\equiv 0$ in a neighborhood of $0$ and $\chi(s)=s$ in a neighborhood of 1, and denoted $\chi^*:=\sup_{t\in (0,1)}\chi'(t)>1$, assume additionally that $\phi>-\frac{1}{\chi^*}$. Then, the following map is also a well-defined diffeomorphism
\begin{align}
    \Psi^{\phi}:\Omega &\to \Omega_{\phi} \\
    (s,\xi)&\mapsto (s+\chi(s)\phi(\xi),\xi)
\end{align}
which, again, induces an isometry
\begin{align}
    \Psi^{\phi}:\left(\Omega, g^{\phi} :=(\Psi^{\phi})^*g\right) \to \left(\Omega_{\phi},g\right).
\end{align}
In particular
\begin{align}
    g^{0}= \dint s^2 + s^2 g^{\sss^{N-1}}
\end{align}
and the Laplace--Beltrami operator is written as
\begin{align}
    \Delta^{g^{0}}=\pder{^2}{s^2}+\frac{(N-1)}{s} \pder{}{s}+\frac{1}{s^2} \Delta^{g^{\sss^{N-1}}}\left(\textnormal{``}=\textnormal{''} \Delta^g\right).
\end{align}
We denote the (outward-pointing) normal unit vectors to $\partial \Omega$ (with respect to the metric $g^\phi$) and to $\partial \Omega_\phi$ (with respect to the metric $g$) respectively by $\nu_{\phi}$ and $\mu_{\phi}$. In the case $\phi \equiv 0$
\begin{align}
    \nu_{0}(1,\xi):= \pder{}{s}\Big|_{(1,\xi)} \quad \andd \quad \mu_{0}(1,\xi):=\dint \Psi^{0}[\nu_0](1,\xi)=\pder{}{r}\Big|_{(1,\xi)}.
\end{align}

\subsection{Some properties of the Dirichlet temperature on Euclidean balls}

Fixed $\phi\in C^{2,\alpha}(\sss^{N-1})$, $\phi >-\frac{1}{\chi^*}$, consider the Dirichlet temperature $\widehat{u}_{\phi}$ of the domain $\Omega_{\phi}$, i.e. the solution to the Cauchy-Dirichlet problem
\begin{align}
    \begin{cases}
        \left(\pder{}{t}-\Delta^g\right)\widehat{u}_{\phi}=0 & \inn (0,+\infty)\times \Omega_{\phi}\\ \widehat{u}_{\phi}=1 & \onn \{0\}\times \Omega_{\phi} \\ \widehat{u}_{\phi}=0 & \onn (0,+\infty)\times \partial \Omega_{\phi}.
    \end{cases}
\end{align}
As a consequence of Proposition \ref{prop_radiality_isoparametric}, if $\phi\equiv 0$, then $\Omega_0$ is isometric to the geodesic ball $B_1\subset \rr{N}$, which is isoparametric, and hence it supports a solution to Problem \ref{Problema}. Hence, in this case, the function $\widehat{u}_0$ is explicit and given by
\begin{align}
\widehat{u}_0(t,r,\xi)=\widehat{v}(t,r\xi)
\end{align}
where $\widehat{v}$ is the Dirichlet temperature of the Euclidean ball $B_1$, i.e. the solution to
\begin{align}
    \begin{cases}
        \left(\pder{}{t}-\Delta^{\rr{N}}\right)\widehat{v}=0 & \inn B_1\\ \widehat{v}=1 & \onn \{0\}\times B_1 \\ \widehat{v}=0 & \onn (0,+\infty)\times \partial B_1.
    \end{cases}
\end{align}
Observe that the function $\widehat{v}$ can be written (with a slight abuse of notation) as $\widehat{v}(t,x)=\widehat{v}(t,|x|)$. Back in polar coordinates, i.e. on $\Omega_0$, we have (with a slight abuse of notation) $\widehat{u}_0(t,r,\xi)=\widehat{u}_0(t,r)$.

\subsection{Operator $H$ and its linearization $\mathbb{L}^t$}
Fix $t>0$, we define the following operator
\begin{align}
    H^{t}: \widetilde{\mathcal{U}}& \to C^{1,\alpha}(\sss^{N-1})\\
    \phi & \mapsto \pder{u_\phi}{\nu_\phi}(t,1,\cdot),
\end{align}
where 
\begin{equation}\label{U tilde}
\widetilde{\mathcal{U}}:=\left\{\varphi \in C^{2,\alpha}(\sss^{N-1})\ :\ \varphi >-\frac{1}{\chi^*}\right\}
\end{equation}
and $u_{\phi}$ is the Dirichlet temperature of the domain $\Omega$ endowed with the Riemannian metric $g^{\phi}$
\begin{align}
    \begin{cases}
        \left(\pder{}{t}-\Delta^{g^{\phi}}\right)u_{\phi}=0 & \inn \Omega\\ u_{\phi}=1 & \onn \{0\}\times \Omega \\ u_{\phi}=0 & \onn (0,+\infty)\times \partial \Omega.
    \end{cases}
\end{align}
In what follows, when there is no risk of confusion, we may drop the superscript $t$ in the notation of $H=H^{t}$.

Observe that, since $(\Omega,g^{\phi})\underset{iso.}{\simeq}(\Omega_{\phi}, g)\underset{iso.}{\simeq}(B_{\phi},g^{\rr{N}})$ and since the heat problem we are considering is invariant under isometries, we have 
\begin{align}
u_{\phi}(t,s,\xi)=\widehat{u}_{\phi}(t,\Psi^{\phi}(s,\xi))=\widehat{u}_{\phi}(t,s+\chi(s)\phi(\xi),\xi).
\end{align}

\begin{lemma}\label{Lem_regularity temperature and flow}
    There exists $\mathcal{U}\subseteq \widetilde{\mathcal{U}}$ such that the maps
    \begin{align}
        (\phi,t)\mapsto u_\phi(t,\cdot) \in C^{2,\alpha}(\overline{\Omega}) \quad \text{and} \quad (\phi,t)\mapsto H^t(\phi)\in C^{1,\alpha}(\sss^{N-1})
    \end{align}
    are real analytic on $\mathcal{U}\times (0,+\infty)$. Moreover, for every $q\in \mathbb{N}\cup\{0\}$ and $0<T_1<T_2<+\infty$, the maps
    \begin{align}
        \phi\mapsto u_\phi \in C^q\big([T_1,T_2]; C^{2,\alpha}(\overline{\Omega})\big) \quad \text{and}\quad \phi\mapsto H^\bullet (\phi) \in C^q\big([T_1,T_2]; C^{1,\alpha}(\sss^{N-1})\big)
    \end{align}
    are smooth, where $H^\bullet(\phi):t\mapsto H^t(\phi)$.
\end{lemma}
We refer to Section \ref{Sec_proof of: Lem_regularity temperature and flow} in the Appendix for the proof of Lemma \ref{Lem_regularity temperature and flow}. In what follows, $\mathcal{U}$ is the set given in Lemma \ref{Lem_regularity temperature and flow}.
\medskip

Let $\Psi: \mathcal{U}\to C^{2,\alpha}(\Omega,([0,+\infty)\times \sss^{N-1})/\sim)$ be the functional defined as $\Psi(\phi)=\Psi^\phi$. For any smooth map
\begin{align}
    m: \mathcal{U}&\to C^{2,\alpha}(\overline{\Omega})\\ \phi&\mapsto m_\phi,
\end{align}
let us denote
\begin{align}
    \mathcal{M}^m: \mathcal{U}&\to C^{1,\alpha}(\partial \Omega)\\ \phi & \mapsto \pder{m_\phi}{\nu_\phi}.
\end{align}
We recall the following lemma, which can be proved by adapting \cite[Lemma 2.5]{FMW18} to our setting.

\begin{lemma}
    For any $w\in C^{2,\alpha}(\sss^{N-1})$ it holds 
    \begin{align}
        D_\phi \Psi^\phi[w](s,\xi)=\chi(s)w(\xi) \pder{}{s}\Bigg|_{(s,\xi)}.
    \end{align}
    and
    \begin{align}
        D_\phi \mathcal{M}(\phi)[w](\xi)=\pder{m_\phi}{\widetilde{\nu}_\phi(w)}(\xi) + \pder{}{\nu_\phi}(D_\phi m_\phi[w])(\xi)
    \end{align}
    where
    \begin{align}
        \widetilde{\nu}_\phi(w)=D_\phi \nu_\phi[w].
    \end{align}
\end{lemma}

In the above notation, $H=\mathcal{M}^m$ where $m:\phi\mapsto u_\phi$. In particular, arguing as in \cite[Lemma 2.1]{FMW18}, since both $u_\phi$ and the metric coefficients of $g^\phi$ are smooth, one can prove that $m$, and hence $H$, is smooth. Moreover, the linearization of $H$ is given by the following lemma.

\begin{lemma}\label{Lem_Dphi_T}
    For any $w\in C^{2,\alpha}(\sss^{N-1})$ it holds
    \begin{align}
        \left(D_\phi \Big|_{\phi\equiv 0} H\right)[w]=\pder{\dot{U}}{s}-w \pder{u}{s}
    \end{align}
    where
    \begin{align}
        \dot{U}:=\left(D_\phi \Big|_{\phi\equiv 0} u_\phi\right) [w]=\frac{\dint}{\dint \epsilon}\Big|_{\epsilon=0} u_{\epsilon w}.
    \end{align}
\end{lemma}
\begin{proof}
    Let us define $\widehat{\mu}_\phi:\sss^{N-1} \to N\partial \Omega_\phi$, where $N\partial \Omega_\phi$ denotes the normal bundle to $\partial \Omega_\phi$, so that
    \begin{align}
        \widehat{\mu}_\phi(\xi):=\mu_\phi \left(\Psi^\phi(1,\xi)\right)
    \end{align}
    and observe that for every $w\in C^{1,\alpha}(\sss^{N-1})$
    \begin{align}\label{Eq_Dphi_mu}
        g (\widehat{\mu}_\phi,\widehat{\mu}_\phi)\equiv 1 \quad \Rightarrow \quad g\left(D_\phi \widehat{\mu}_\phi[w],\widehat{\mu}_\phi\right)\equiv 0.
    \end{align}
    Since $\Psi^\phi:(\Omega,g^\phi)\to (\Omega_\phi,g)$ defines an isometry, we have
    \begin{align}
        H(\phi)(\xi)&=g^\phi(\nabla^{g^\phi} u_\phi, \nu_\phi)\Big|_{(1,\xi)}\\
        &=g(\nabla^g \widehat{u}_\phi, \widehat{\mu}_\phi)\Big|_{\Psi^\phi(1,\xi)}.
    \end{align}
    It follows that for every $w\in C^{2,\alpha}(\sss^{N-1})$ and $\xi \in \sss^{N-1}$
    \begin{align}\label{Eq_Dphi_h_app1}
        \left(D_\phi \Big|_{\phi\equiv 0}H(\phi)\right)[w]&=\left(D_\phi \Big|_{\phi\equiv 0}g\left(\nabla^g \widehat{u}_\phi, \widehat{\mu}_\phi\right)\right)[w]\\
        &=\underbrace{g\Big(\underbrace{\nabla^g \widehat{u}_0}_{\parallel \widehat{\mu}_0}, \underbrace{D_\phi \Big|_{\phi\equiv 0}\widehat{\mu}_\phi[w]}_{\bot \widehat{\mu}_0\ \textnormal{by \eqref{Eq_Dphi_mu}}}\Big)}_{=0}+g\left(D_\phi\Big|_{\phi\equiv 0}\nabla^g \widehat{u}_\phi[w], \widehat{\mu}_0\right)\\
        &=g\left(D_\phi\Big|_{\phi\equiv 0}\nabla_g \widehat{u}_\phi[w], \widehat{\mu}_0\right).
    \end{align}
Defining the variation $\phi_\epsilon:=\epsilon w$ for $\epsilon>0$ small enough, one has
    \begin{align}
        \Big(D_\phi & \Big|_{\phi \equiv 0} \nabla^g \widehat{u}_\phi\Big)[w] =\left(D_\phi \Big|_{\phi \equiv 0} \left(\dint \Psi^\phi \left[\nabla^{g^\phi}u_\phi\right]\right)\right)[w]\\
        =&\frac{\dint}{\dint \epsilon}\Big|_{\epsilon=0}\left(\dint \Psi^{\phi_\epsilon} \left[\nabla^{g^\phi_\epsilon}u_{\phi_\epsilon}\right]\right)\\
        =&\frac{\dint}{\dint \epsilon}\Big|_{\epsilon=0} \left( \left((1+\chi'(s)\epsilon w)\dint s\ \pder{}{r} + \chi(s)\epsilon \dint w\  \pder{}{r} + \textnormal{Id}_{T^*\sss^{N-1}\otimes T\sss^{N-1}}\right)\left[\pder{u_0}{s} \pder{}{s}\right] \right)\\
        & +\left(\dint s  \pder{}{r} + \textnormal{Id}_{T^*\sss^{N-1}\otimes T\sss^{N-1}}\right) \left[\frac{\dint}{\dint \epsilon}\Big|_{\epsilon=0}\nabla^{g^{\phi_\epsilon}}u_{\phi_\epsilon}\right]\\
        =&\chi'(s) w \pder{u_0}{s}\pder{}{r}\\
        &+\left(\dint s  \pder{}{r} + \textnormal{Id}_{T^*\sss^{N-1}\otimes T\sss^{N-1}}\right) \left[\left(\frac{\dint}{\dint \epsilon}\Big|_{\epsilon=0}(g^{\phi_\epsilon})^{ij}\right) \partial_i u_{0}\partial_j+(g^{0})^{ij} \partial_i \left( \frac{\dint}{\dint \epsilon}\Big|_{\epsilon=0} u_{\phi_\epsilon}\right) \partial_j \right].
    \end{align}
    Hence, noticing that
    \begin{align}
        \frac{\dint}{\dint \epsilon}\Big|_{\epsilon=0} \left(g^{\phi_\epsilon}\right)^{-1}=-2\chi'(s)w \pder{}{s} \pder{}{s}-\frac{2\chi(s)}{s^2} \pder{}{s} \nabla^{\sss^{N-1}} w - \frac{2\chi(s)w}{s^3}(g^{\sss^{N-1}})^{-1}
    \end{align}
    and denoting
    \begin{align}
        \dot{U}:=\frac{\dint}{\dint \epsilon}\Big|_{\epsilon=0} u_{\phi_\epsilon},
    \end{align}
    we get, at $s=1$,
    \begin{align}
         &\left(\dint s  \pder{}{r} + \textnormal{Id}_{T^*\sss^{N-1}\otimes T\sss^{N-1}}\right) \left[\left(\frac{\dint}{\dint \epsilon}\Big|_{\epsilon=0}(g^{\phi_\epsilon})^{ij}\right) \partial_i u_{0}\partial_j+(g^0)^{ij} \partial_i \left( \frac{\dint}{\dint \epsilon}\Big|_{\epsilon=0} u_{\phi_\epsilon}\right) \partial_j \right]\\
         &=-2w \pder{u_0}{s}\pder{}{r}-\pder{u_0}{s} \nabla^{\sss^{N-1}}w+ \pder{\dot{U}}{s}\pder{}{r}+ \nabla^{\sss^{N-1}} \dot{U}.
    \end{align}
    Observing that $\widehat{\mu}_0=\pder{}{r}$, and recalling that $\Psi^{\phi}$ defines an isometry, we finally obtain
    \begin{align}
        \left(D_\phi \Big|_{\phi\equiv 0}H(\phi)\right)[w]&= \pder{\dot{U}}{s}-w\pder{u_0}{s}.
    \end{align}
\end{proof}

Next, we recall the following result proved, in a more general form, in \cite[Lemma 2]{GMR24}.

\begin{lemma}[Lemma 2 in \cite{GMR24}]\label{Lem_GMR24}
    Let $(M,g)$ be a Riemannian manifold and $g^\epsilon$ be a differentiable variation of the metric $g^0$. Then, for every smooth function $f$
    \begin{align}
        \frac{\dint}{\dint \epsilon}\Big|_{\epsilon=0} \Delta^{g^\epsilon}f=g^0\left(\frac{1}{2} \dint h- \textnormal{div}^{g^0} (S), \dint f\right)- g^0(S,(\nabla^{g^0})^2 f),
    \end{align}
    where $S=\frac{\dint}{\dint \epsilon}\Big|_{\epsilon=0} g^\epsilon$ and $h=g^0(S,g^0)$.
\end{lemma}

As a consequence, in our case we get

\begin{corollary}\label{Cor_GMR24}
    Let $w\in C^{2,\alpha}(\sss^{N-1})$ and denote $\{\phi_\epsilon=\epsilon w\}_{\epsilon>0}$, $\epsilon$ small enough. Then, for every smooth function $f:\Omega \to \rr{}$ depending only on $s$ (i.e. ``radial"), we have
    \begin{align}
        \frac{\dint}{\dint\epsilon}\Big|_{\epsilon=0} \Delta^{g^{\phi_\epsilon}} f=-2\chi'(s)w \pder{^2 f}{s^2}-\left[\chi''(s)+\left(\frac{\chi'(s)}{s}+\frac{\chi(s)}{s^2}\right)(N-1)\right]\pder{f}{s}w-\frac{\chi(s)}{s^2}\pder{f}{s}\Delta^{\sss^{N-1}}w.
    \end{align}
\end{corollary}
\begin{proof}
    In the notation of Lemma \ref{Lem_GMR24}, we have
    \begin{align}
        S=2 \chi'(s) w\ \dint s^2 + 2\chi(s)\ \dint s \dint w + 2 s \chi(s) w\ g^{\sss^{N-1}} \quad \andd \quad h=2\left(\chi'(s)+\frac{\chi(s)}{s}(N-1)\right)w.
    \end{align}
    Since $f$ is radial, it follows that
    \begin{align}
        g^0(\dint h, \dint f)=2\left[\chi''(s)+\left(\frac{\chi'(s)}{s}-\frac{\chi(s)}{s^2}\right)(N-1)\right]\pder{f}{s}w.
    \end{align}
    Denoting $\nabla^2:=(\nabla^{g^0})^2$, we have
    \begin{align}
        \nabla^2 f = \pder{^2 f}{s^2}\ \dint s^2 + s (g^{\sss^{N-1}})_{ij} \pder{f}{s}\ \dint x^i \ \dint x^j
    \end{align}
    which yields
    \begin{align}\label{Cor_GMR24_app2}
        g^0(S,(\nabla^{g^0})^2 f) =2\chi'(s)w \pder{^2 f}{s^2}+ \frac{2(N-1)\chi(s) w}{s^2}\pder{f}{s}.
    \end{align}
    Lastly, since $f$ is radial, for the computation of $g^{0}\left(\textnormal{div}^{g^0}(S), \dint f\right)$ we only need to compute the $s$-component of $\textnormal{div}^{g^0}(S)$, which is given by
    \begin{align}
        (\textnormal{div}^{g^0}(S))_s=2\left[\chi''(s)+\left(\frac{\chi'(s)}{s}-\frac{\chi(s)}{s^2}\right)(N-1)\right]w+\frac{\chi(s)}{s^2}\Delta^{\sss^{N-1}}w,
    \end{align}
    and hence
    \begin{align}\label{Cor_GMR24_app3}
        g^{0}\left(\textnormal{div}^{g^0}(S), \dint f\right)=2\left[\chi''(s)+\left(\frac{\chi'(s)}{s}-\frac{\chi(s)}{s^2}\right)(N-1)\right]\pder{f}{s}w+\frac{\chi(s)}{s^2}\Delta^{\sss^{N-1}}w\pder{f}{s}.
    \end{align}
    By putting together the previous formulas, we obtain the claim.
\end{proof}

As a consequence of Lemma \ref{Cor_GMR24} and Lemma \ref{Lem_regularity temperature and flow} (and of Step 3 in the proof of the latter lemma), it follows that the function $\dot{U}=\frac{\dint}{\dint \epsilon}\Big|_{\epsilon=0} u_{\phi_\epsilon}$ defined in Lemma \ref{Lem_Dphi_T} satisfies
\begin{align}
    \begin{cases}
        \left(\pder{}{t}-\Delta^{g^0}\right)\dot{U}=-2\chi'(s)w \pder{^2 u_0}{s^2}-\left[\chi''(s)+\left(\frac{\chi'(s)}{s}+\frac{\chi(s)}{s^2}\right)(N-1)\right]\pder{u_0}{s}w\\
        \quad \quad \quad \quad \quad \quad \quad \ -\frac{\chi(s)}{s^2}\pder{u_0}{s}\Delta^{\sss^{N-1}}w & \inn (0,+\infty)\times \Omega\\
        \dot{U}=0 & \onn \{0\}\times \Omega\\
        \dot{U}=0 & \onn (0,+\infty)\times \partial \Omega.
    \end{cases}
\end{align}
In the particular case where $w=w_n$ is an eigenfunction of $-\Delta^{g^{\sss^{N-1}}}$ associated with the $n$-th eigenvalue $\eta_n=n(n+N-2)$, $n\geq 1$, then we get
\begin{align}\label{prob_1}
    \begin{cases}
        \left(\pder{}{t}-\Delta^{g^0}\right)\dot{U}=-2\chi'(s)w_n \pder{^2 u_0}{s^2}-\left[\chi''(s)+\left(\frac{\chi'(s)}{s}{+}\frac{\chi(s)}{s^2}\right)(N-1)\right]\pder{u_0}{s}w_n\\
        \quad \quad \quad \quad \quad \quad \quad +\frac{\chi(s)}{s^2}\pder{u_0}{s}\eta_n w_n & \inn (0,+\infty)\times \Omega\\
        \dot{U}=0 & \onn \{0\}\times \Omega\\
        \dot{U}=0 & \onn (0,+\infty)\times \partial \Omega.
    \end{cases}
\end{align}
We recall that the initial condition $\dot{U}(0,\cdot)=0$ in the above, has to be understood as the following trace identity in $L^2(\Omega)$:
\begin{equation}
    \lim_{t\to 0} \norm{\dot{U}(t,\cdot)}{L^2(\Omega)}=0.
\end{equation}
Since the function $u_0$ is radial, i.e. it does not depend on $\xi \in \sss^{N-1}$, by uniqueness we may assume that $\dot{U}$ is in the form
\begin{align}\label{eq_relation U V w}
    \dot{U}(t,s,\xi)=V(t,s)w_n(\xi), 
\end{align}
where $V$ satisfies the following ODE problem
\begin{align}\label{problem V}
    \begin{cases}
        \left(\pder{}{t}-\mathcal{L}^n\right) V=F^n(t,s) & \inn (0,+\infty)\times (0,1)\\
        V=0 & \onn \{0\}\times (0,1)\\
        V=0 & \onn (0,+\infty)\times \{1\}\\
        V=0 & \onn (0,+\infty)\times \{0\},
    \end{cases}
\end{align}
where
\begin{align}
    \mathcal{L}^n:=\pder{^2}{s^2}+\frac{N-1}{s} \pder{}{s}-\frac{\eta_n}{s^2},
\end{align}
\begin{align}
    F^n(t,s):&=-2\chi'(s) \pder{^2 u_0}{s^2}-\left[\chi''(s)+\left(\frac{\chi'(s)}{s}+\frac{\chi(s)}{s^2}\right)(N-1)\right]\pder{u_0}{s}+\frac{\chi(s)}{s^2}\pder{u_0}{s}\eta_n \\
    &=-2\chi'(s)\pder{^2 u_0}{s^2}-\left(\chi''(s)+\frac{N-1}{s}\chi'(s)\right) \pder{u_0}{s}+\frac{\eta_n-(N-1)}{s^2}\chi(s) \pder{u_0}{s},
\end{align}
and the initial condition $V(0,\cdot)=0$ has to be understood as the following trace identity in $L^2(\dint\mu)$:
\begin{equation*}
   \lim_{t\to 0} \norm{V(t,\cdot)}{L^2(\dint\mu)}=0, 
\end{equation*}
where $L^2(\dint\mu)$ is the $L^2$-space on $(0,1)$ defined with respect to the measure 
\begin{equation*}\label{dmu}
    \dint\mu(s):=s^{N-1}ds.
\end{equation*}
\begin{remark}
    We observe that the regularity of $\dot{U}$ at $s=0$ forces
    \begin{align}
        \dot{U}(t,0,\xi)=0 \quad \forall t>0, \forall \xi \in \sss^{N-1},
    \end{align}
    implying that $V(t,0)=0$ for every $t>0$. Thus, the latter condition in \eqref{problem V} in implicitly forced by the coupling the problem \eqref{prob_1} with the assumption \eqref{eq_relation U V w}.
\end{remark}

By Lemma \ref{Lem_Dphi_T}, we have
\begin{align}
    \left(D_\phi \Big|_{\phi\equiv 0} H\right)[w_n](t,1,\xi)=\left[\pder{V}{s}(t,1)-\pder{u_0}{s}(t,1)\right] w_n(\xi),
\end{align}
that is, every spherical harmonic $w_n$ is an eigenfunction for
\begin{align}
    w\mapsto \mathbb{L}^t[w]:=\left(D_\phi \Big|_{\phi\equiv 0} H\right)[w](t,1,\cdot)
\end{align}
with associated eigenvalue
\begin{align}
    \sigma_n^t:=\pder{V}{s}(t,1)-\pder{u_0}{s}(t,1).
\end{align}
Recall that $V=V^n$ depends on $w_n$, hence, we stress its dependence in the $n$-th eigenelement by using the superscript $n$.

\section{Spectral and operator properties of $\mathbb{L}^t$}\label{sec:linearization}

In the present section, we study some properties of $\mathbb{L}^t$ and of its spectrum. First, let us introduce a comparison lemma, which will turn out to be useful for the subsequent computations.
\begin{lemma}\label{comparison lemma}
Let $n\ge1$, $0<T$. Suppose that a function
\begin{equation*}
 h\in C\left((0,T]\times[0,1]\right)\cap C_t^1C_x^2\left((0,T)\times(0,1)\right)
\end{equation*}
satisfies
\begin{equation*}
\begin{cases}
(\partial_t-\mathcal{L}^n)h\le 0\quad \text{in }(0,T)\times (0,1),\\    
h(t,0)\le 0, \quad h(t,1)\le 0 \quad \text{for }t\in (0,T).\\
\end{cases}
\end{equation*}
If 
\begin{equation*}
    \lim_{t\to 0} \norm{h_+(t,\cdot)}{L^2(d\mu)}=0, 
\end{equation*}
then $h\le 0$ in $(0,T]\times [0,1]$.    
Moreover, fix \(t_0\in(0,T)\). If \(h\) is not identically zero on \((0,t_0)\times(0,1)\), then
\[
h(t_0,s)<0\qquad(0<s<1).
\]
If, in addition, \(h(t_0,1)=0\) and the one-sided derivative exists, then
\[
\partial_s h(t_0,1)>0.
\]
\end{lemma}
\begin{proof}
By assumption, $h$ satisfies the following:
\begin{equation}\label{h equation a}
\partial_t h - s^{1-N}\partial_s (s^{N-1}\partial_s h) + \frac{\eta_n}{s^2} h \le 0\quad \text{for }s\in (0,1), t\in (0,T).
\end{equation}
Take an arbitrary $\varepsilon>0$ and set $p_\varepsilon:=(h-\varepsilon)_+$. Multiply \eqref{h equation a} by $p_\varepsilon s^{N-1}$ and integrate in $\dint s$ from $s=0$ to $s=1$. Making use of the identities 
\begin{equation*}
    p_\varepsilon h = p_\varepsilon^2,\quad \partial_s p_\varepsilon \partial_s h = (\partial_s p_\varepsilon)^2,\quad \partial_t p_\varepsilon \partial_t h = (\partial_t p_\varepsilon)^2\quad \text{for a.e. }s\in(0,1), 
\end{equation*}
we get
\begin{equation*}
\frac12\frac{\dint}{\dint t}\int_0^1p_\varepsilon^2\, \dint\mu
+\int_0^1|\partial_sp_\varepsilon|^2\, \dint\mu
+\eta_n\int_0^1\frac{h\,p_\varepsilon}{s^2}\, \dint\mu
\le 0.
\end{equation*}
As a result, $\norm{p_\varepsilon(t,\cdot)}{L^2(\dint\mu)}$ is a monotone non-increasing function of $t$. Take now arbitrary $0<a<b<T$. We have
\begin{equation*}
\norm{p_\varepsilon(b,\cdot)}{L^2(\dint\mu)}
\le \norm{p_\varepsilon(a,\cdot)}{L^2(\dint\mu)},
\end{equation*}
whence, by taking $\varepsilon\to 0$,
\begin{equation*}
    \norm{h_+(b,\cdot)}{L^2(\dint\mu)}
\le \norm{h_+(a,\cdot)}{L^2(\dint\mu)}.
\end{equation*}
We then let $a\to 0$: the desired nonpositivity of $h$ then follows from the arbitrariness of $b\in (0,T)$.
Finally, the parabolic strong maximum principle \cite[Theorem 2.7]{Li96} gives strict negativity at every interior point at time \(t_0\), and the parabolic Hopf lemma \cite[Lemma 2.8]{Li96} gives the stated derivative at \(s=1\). Both results apply on strips bounded away from \(s=0\), where the coefficients are smooth and bounded.
\end{proof}

Set
        \begin{align}
            W(t,s):=\chi(s)\pder{u_0}{s}(t,s)
        \end{align}
        A direct computation shows that
        \begin{align}
            \left(\pder{}{t}-\mathcal{L}^n\right)W=F^{n}.
        \end{align}
         Moreover, by definition, $W$ does not depend on $n$.
        It follows that the function $V$ can be written as $V=W-z_n$ where $z_n$ satisfies
       \begin{equation}\label{z_n eq}
            \begin{cases}
                \left(\pder{}{t}-\mathcal{L}^n\right)z_n=0 & \inn (0,+\infty)\times (0,1)\\
                z_n=W & \onn \{0\}\times (0,1)\\
                z_n=0 & \onn (0,+\infty)\times \{0\}\\
                z_n=\pder{u_0}{s}=\psi(t) & \onn (0,+\infty)\times \{1\}.
            \end{cases}
        \end{equation}
Where the initial condition $z_n(0,\cdot)=W(0,\cdot)$ holds as a $L^2(\dint\mu)$-trace:
\begin{equation*}
   \lim_{t\to 0} \norm{z_n(t,\cdot)-W(t,\cdot)}{L^2(\dint\mu)}=0. 
\end{equation*}
In particular, we remark that the point $(t,s)=(0,1)$ is an incompatible corner for the problem above, where the boundary conditions cannot hold continuously in the classical sense. 
As the following lemma shows, the solutions to the problem above are ordered pointwise with respect to $n$.
\begin{lemma}\label{lem comparison z_n}
    For \(1\le i<j\),
\[
\quad z_i(t,s)<z_j(t,s)<0
\qquad \text{for all } t>0,\ 0<s<1.
\]
In particular, \(|z_n(t,s)|\le |z_1(t,s)|\) for every \(n\ge1\).
\end{lemma}
\begin{proof}
    First, we will show that $z_n\ge 0$. To this end, recall that \(W=\chi\,\partial_su_0\le0\). Indeed, comparison with time translates gives \(\partial_tu_0\le0\), and integration of the radial heat equation gives, for any $0<s_0<1$,
    \begin{equation*}
    |\partial \mathbb{B}_{s_0}| \partial_s u_0(t,s_0)= \int_{\partial \mathbb{B}_{s_0}} \partial_\nu u_0(t,x) \dint \sigma^{g^0}_x = \int_{\mathbb{B}_{s_0}} \Delta u_0(t,x)\dvol^{g^0}_x = \int_{\mathbb{B}_{s_0}} \partial_t u_0(t,x)\dvol^{g^0}_x\le 0,    
    \end{equation*}
    where $\mathbb{B}_s:=\{x=(s,\xi)\in \Omega\ :\ s<s_0\}$.
    Since \(\chi\ge0\), it follows that \(W\le0\). In particular,
\[
(z_n)_+=(W-V^n)_+\le |V^n|.
\]
Thus \((z_n)_+\) has zero \(L^2(\dint \mu)\) initial trace. Moreover, since
\begin{equation*}
    (\partial_t-\mathcal{L}^n)z_n=0, \quad z_n(t,0)=0,\quad z_n(t,1)=\psi(t)<0\quad \text{for all }t>0,\, s\in (0,1),
\end{equation*}
Lemma~\ref{comparison lemma} gives $z_n\le 0$. Moreover, since for every $t>0$ we have $z_n(t,1)=\psi(t)<0$, by continuity, $z_n(t,s)<0$ for $s$ sufficiently close to $1$. In particular, $z_n$ is not identically zero and thus, the second part of Lemma~\ref{comparison lemma} gives $z_n<0$ in the interior. 
Now fix \(i<j\). The difference \(h:=z_i-z_j\) vanishes at both spatial endpoints and satisfies
\begin{equation}\label{some sign is negative and we are happy about it}
(\partial_t-\mathcal{L}^j)h=\frac{\eta_j-\eta_i}{s^2}\,z_i<0.
\end{equation}
Here the common term \(W\) cancels, so
\[
h=V^j-V^i\longrightarrow0
\quad\text{in }L^2(d\mu)\quad\text{as }t\to 0.
\]
A direct application of Lemma~\ref{comparison lemma} gives \(h\le0\). 
Furthermore, the strict sign in \eqref{some sign is negative and we are happy about it} implies that $h$ is not constant. The second part of Lemma~\ref{comparison lemma} then yields the desired pointwise estimate \(z_i<z_j\).
\end{proof}

\begin{proposition}\label{Prop_properties_spectrum}
    Let $t_1>0$. The following properties hold:
    \begin{enumerate}
        \item $\lim_{n\to +\infty} \frac{\sigma_n^{t_1}}{n}=-\pder{u_0}{s}(t_1,1)\in (0,+\infty)$;

        \item $\sigma_i^{t_1}<\sigma_j^{t_1}$ for every $i,j\in \mathbb{N}$, $i<j$;

        \item $\sigma_1= 0$. Hence, $\sigma_n^{t_1}>0$ for every $n\in \mathbb{N}$, $n\geq 2$.
    \end{enumerate}
\end{proposition}
\begin{proof}\ 
    \begin{enumerate}
        \item Since $\pder{u_0}{s}(t_1,1)$ does not depend on $n$, for studying the asymptotic behavior (with respect to $n$) of $\frac{\sigma_n}{n}$ we only need to study that of $\frac{1}{n}\pder{V}{s}(t_1,1)$. To this aim, consider the following quantity
        \begin{align}
            \psi(t):=\pder{u_0}{s}(t,1)<0.
        \end{align}
        Now we observe that $\mathcal{L}^n(s^n)=0$ for every $n\in \mathbb{N}$ and hence the function $l_n(s)=s^n$ satisfies
        \begin{align}
            \left(\pder{}{t}-\mathcal{L}^n\right)l_n=0 \quad \inn (0,+\infty)\times (0,1).
        \end{align}
        
        \noindent Hence, it remains to study the asymptotic behavior of $z_n$. Denote
        \begin{align}
            M_n:=\sup_{s\in \left(\frac{1}{2},1\right)} \frac{|z_n(t_1,s)-\psi(t_1)s^n|}{1-l_n(s)},
        \end{align}
        and consider the functions $B_\pm(s):=\psi(t_1) l_n(s) \pm M_n (1-l_n(s))$. Since, for every fixed $s\in \left(\frac{1}{2},1\right)$,
        \begin{align}
            M_n(1-l_n(s))\geq |z_n(t_1,s)-\psi(t_1)s^n|
        \end{align}
        it follows that for any $s\in \left(\frac{1}{2},1\right)$ it holds
        \begin{align}
            B_+(s)\geq z_n(t_1,s)\geq B_-(s)
        \end{align}
        together with
        \begin{align}
            B_+(1)=\psi(t_1)=z_n(t,1)=B_-(1).
        \end{align}
        This implies that
        \begin{align}
            \pder{B_+}{s}(1)\leq \pder{z_n}{s}(1)\leq \pder{B_-}{s}(1).
        \end{align}
        Observe that
        \begin{align}
            \lim_{n\to +\infty} \frac{1}{n}\pder{B_+}{s}(1)&=\lim_{n\to +\infty} \frac{\psi(t_1)n-M_n n}{n}\\
            &= \psi(t_1)-\lim_{n\to +\infty}M_n\\
            &=\psi(t_1),
        \end{align}
        where the last identity follows by Lemma \ref{Lem_M_n->0} with $s_0=\frac{1}{2}$ and $t=t_1$. Similarly
        \begin{align}
            \lim_{n\to +\infty} \frac{1}{n}\pder{B_-}{s}(1)&=\psi(t_1)
        \end{align}
        hence providing
        \begin{align}
            \lim_{n\to +\infty} \frac{1}{n}\pder{z_n}{s}(t_1,1)=\psi(t_1)=\pder{u_0}{s}(t_1,1)
        \end{align}
        and getting
        \begin{align}
            \lim_{n\to +\infty} \frac{\sigma_n}{n}&=\lim_{n\to +\infty} -\frac{1}{n} \pder{z_n}{s}(t_1,1)\\
            &=- \pder{u_0}{s}(t_1,1).
        \end{align}

    \item Let $i<j$ and observe that
    \begin{align}\label{App_sigma_j-sigma_i}
        \sigma_j-\sigma_i= \pder{(z_i-z_j)}{s}(t_1,1)>0,
    \end{align}
where the last inequality follows from the second part of Lemma~\ref{comparison lemma} applied to $z_i-z_j$ with Lemma~\ref{lem comparison z_n} at hand.
    
    \item If $n=1$,
    \begin{align}
        \mathcal{L}^1=\pder{^2}{s^2}+\frac{N-1}{s} \pder{}{s}-\frac{N-1}{s^2}.
    \end{align}
    Since $u_0$ satisfies
    \begin{align}
        \pder{u_0}{t}=\pder{^2 u_0}{s^2}+\frac{N-1}{s} \pder{u_0}{s},
    \end{align}
    we get
    \begin{align}
        \pder{}{t}\left(\pder{u_0}{s}\right)&=\pder{}{s}\left(\pder{u_0}{t}\right)\\
        &=\pder{}{s}\left[\left(\pder{^2 u_0}{s^2}+\frac{N-1}{s} \pder{u_0}{s} \right)\right]\\
        &=\mathcal{L}^1 \left(\pder{u_0}{s}\right).
    \end{align}
    Hence, the function $q(t,s):=\pder{u_0}{s}(t,s)$ satisfies
    \begin{align}
        \begin{cases}\left(\pder{}{t}-\mathcal{L}^1\right)q=0 & \inn (0,+\infty)\times (0,1)\\
        q=W & \onn \{0\}\times (0,1)\\
        q=\psi(t) & \onn (0,+\infty)\times \{1\},
        \end{cases}
    \end{align}
    where the initial condition $q(0,\cdot)=W(0,\cdot)$ holds as a $L^2(\text{d}\mu)$-trace. Hence, by uniqueness, $z_1=q$, implying that
    \begin{align}
        V^1(t,s)=(s-1)\pder{u_0}{s}(t,s)
    \end{align}
    and hence
    \begin{align}
        \pder{V^1}{s}(t,s)=\pder{u_0}{s}(t,s)+(s-1)\pder{^2 u_0}{s^2}(t,s)
    \end{align}
    providing
    \begin{align}
        \sigma_1=\pder{V^1}{s}(t_1,1)- \pder{u_0}{s}(t_1,1)=0.
    \end{align}
    To conclude, just observe that, by $(2)$, $\sigma_n>\sigma_1=0$ for every $n\in \mathbb{N}$, $n\geq 2$.
    \end{enumerate}
\end{proof}

\begin{remark}\label{Rmk_sigma_n_alternative_form}
            We observe that since $V=W-z_n$, it follows
            \begin{align}                \sigma_n&=-\pder{z_n}{s}(t_1,1)+ \pder{^2 u_0}{s}(t_1,1)\\
                &=-\pder{z_n}{s}(t_1,1) + \left[\pder{u_0}{t}(t_1,1)-(N-1)\pder{u_0}{s}(t_1,1)\right].
            \end{align}
            Recalling that $u_0(t,1)=0$ for every $t>0$, we get $\pder{u_0}{t}(t_1,1)=0$ and hence
            \begin{align}                \sigma_n&=-\pder{z_n}{s}(t_1,1) - (N-1)\pder{u_0}{s}(t_1,1).
            \end{align}
\end{remark}

We conclude the section by proving some spectral properties that will be useful in what follows. To this aim, we observe that, by Proposition \ref{Prop_properties_spectrum}, $\sigma_1^t= 0$ and hence, by Remark \ref{Rmk_sigma_n_alternative_form},
\begin{align}
    \pder{z_1}{s}(t,1)=-(N-1)\pder{u_1}{s}(t,1).
\end{align}
If we introduce the following notation
\begin{align}
    c_n:=\eta_n-\eta_1 \quad \andd \quad v_n:=\frac{z_n-z_1}{c_n},
\end{align}
we get, again by Remark \ref{Rmk_sigma_n_alternative_form},
\begin{align}\label{Eq_sigma_using_v_n}
    \sigma_n^t=-c_n \pder{v_n}{s}(t,1).
\end{align}
Note that $v_n>0$ by Lemma \ref{lem comparison z_n}.

\begin{lemma}\label{Lem_technical_1} In the above notation, for every $n\in \mathbb{N}$
    \begin{enumerate}
        \item the function $t\mapsto \sigma_n^t$ is analytic;
        \item $\displaystyle \lim_{t\to 0} \sigma_n^t = \frac{c_n}{2}$.
    \end{enumerate}
\end{lemma}
\begin{proof}
    Let us start by fixing any $n$-th eigenfunction $w_n$ of $-\Delta^{\sss^{N-1}}$. It is well known that both the Dirichlet temperature $u_0$ and the Dirichlet heat flow $\pder{u_0}{s}$ are analytic as maps from $(0,+\infty)$ to $C^\infty([0,1])$ (see \cite{Pa83}). In particular, $t\mapsto \pder{u_0}{s}(t,1)$ is analytic in $t>0$ (as observed also in \cite{CP26}; see also Lemma \ref{Lem_regularity temperature and flow} or Lemma \ref{Lem_analyticity_preservation} for an alternative proof). Moreover, by the smoothness of $u_0$ and its regularity at $s=0$, it also follows that $\frac{1}{s}\pder{u_0}{s}$ is smooth in $(0,+\infty)\times [0,1]$ and analytic as $(0,+\infty)\to C^\infty([0,1])$. Hence, $F^n$ is smooth in $(0,+\infty)\times [0,1]$ and analytic with respect to the variable $t$ as a map
    \begin{align}
        (0,+\infty)&\to C^\infty([0,1])\\ t&\mapsto F^n(t,\cdot).
    \end{align}
    Denoted by $\mathcal{P}^n_t$ and $k^n$ the Dirichlet heat semigroup and the Dirichlet heat kernel associated to the operator $\mathcal{L}^n$, respectively, by the Duhamel formula
    \begin{align}
        V_n(t,s)=\int_0^t \mathcal{P}_{t-\tau}^n[F^n](\tau,s)\dint{\tau}=\int_0^t \int_0^1 k^n(t-\tau,s,r) F^n(\tau,r)\ \dint{r}\ \dint{\tau}.
    \end{align}
    Since the semigroup $\mathcal{P}_t^n$ is an analytic semigroup and since $F^n$ is analytic in $t$, it follows that the map 
    \begin{align}
        (0,+\infty)&\to C^\infty([0,1])\\
        t&\mapsto V_n(t,\cdot)
    \end{align}
    is analytic (see \cite{Pa83, Am95}). Hence, the map $t\mapsto \pder{V^n}{s}(t,1)$ is analytic (see also Lemma \ref{Lem_analyticity_preservation}). By the explicit expression of $\sigma_n^t$, the first claim follows.

    In the following, we will show $(2)$. 
    The case $n=1$ follows from $\sigma_1^t=c_1=0$. Fix $n\ge2$.
Recall that
\[
\mathcal{L}^n
=
\partial_s^2+\frac{N-1}{s}\partial_s-\frac{\eta_n}{s^2},
\qquad
(\partial_t-\mathcal{L}^n)v_n
=
-\frac{1}{s^2}\partial_su_0,
\qquad
\sigma_n^t=-c_n\partial_sv_n(t,1).
\]
Set
\[
\zeta(s):=\frac{1-s}{2s},
\qquad
h_n(t,s):=v_n(t,s)-\zeta(s)\bigl(1-u_0(t,s)\bigr).
\]
Since $\zeta'(s)=-1/(2s^2)$, the product rule and the heat equation
for $u_0$ give
\[
(\partial_t-\mathcal{L}^n)
\bigl[\zeta(1-u_0)\bigr]
=
-\frac{1}{s^2}\partial_su_0
-(\mathcal{L}^n\zeta)(1-u_0).
\]
Consequently,
\[
(\partial_t-\mathcal{L}^n)h_n
=
(\mathcal{L}^n\zeta)(1-u_0).
\]
Because $0\le u_0\le1$, there exists a constant $M\ge0$ such that
\[
\bigl|(\partial_t-\mathcal{L}^n)h_n(t,s)\bigr|
\le M
\qquad
\text{for }t>0,\quad s\in[1/2,1].
\]
Moreover,
\[
h_n(t,1)=0
\qquad\text{for }t>0,
\qquad
\lim_{t\downarrow0}
\|h_n(t,\cdot)\|_{L^2(1/2,1)}=0.
\]
The latter follows from the zero $L^2$ initial trace of $v_n$
and dominated convergence applied to $\zeta(1-u_0)$ as
$t\downarrow0$.

For every fixed $\rho\in[1/2,1)$, interior parabolic regularity gives
\[
\lim_{t\downarrow0}u_0(t,\rho)=1,
\qquad
\lim_{t\downarrow0}\partial_su_0(t,\rho)=0.
\]
Together with the previously established comparison
\[
0\le v_n(t,\rho)
\le-\frac{1}{c_n}\partial_su_0(t,\rho),
\]
this implies
\[
\lim_{t\downarrow0}h_n(t,\rho)=0.
\]

Fix $0<\delta<1/2$, put $\rho=1-\delta$, and define
\[
\beta_\delta(s)
:=
K\bigl[\delta^2-(s-\rho)^2\bigr],
\qquad
s\in[\rho,1],
\]
where $K:=M+1$ is independent of $\delta$. Then
\[
\beta_\delta\ge0,
\qquad
\beta_\delta(\rho)=K\delta^2,
\qquad
\beta_\delta(1)=0,
\]
and
\[
-\mathcal{L}^n\beta_\delta
=
2K+\frac{2K(N-1)}{s}(s-\rho)
+\frac{\eta_n}{s^2}\beta_\delta
\ge2K\ge M.
\]
Since $\lim_{t\downarrow0}h_n(t,\rho)=0$, there exists
$T_\delta>0$ such that
\[
|h_n(t,\rho)|\le K\delta^2
\qquad
\text{for }0<t\le T_\delta.
\]
The parabolic comparison principle, applied to
$h_n-\beta_\delta$ and $-h_n-\beta_\delta$, therefore yields
\[
|h_n(t,s)|\le\beta_\delta(s)
\qquad
\text{for }0<t\le T_\delta,\quad \rho\le s\le1.
\]
Here, the comparison uses the zero $L^2$ initial trace of $h_n$,
so no continuity at the initial boundary corner is required.

For every fixed $t\in(0,T_\delta]$, dividing by $1-s$ and
letting $s\uparrow1$ gives
\[
|\partial_sh_n(t,1)|
=
\lim_{s\uparrow1}\frac{|h_n(t,s)|}{1-s}
\le
\lim_{s\uparrow1}\frac{\beta_\delta(s)}{1-s}
=
2K\delta.
\]
Hence
\[
\limsup_{t\downarrow0}|\partial_sh_n(t,1)|
\le2K\delta.
\]
Letting $\delta\downarrow0$, and recalling that $K$ is independent
of $\delta$, we obtain
\[
\lim_{t\downarrow0}\partial_sh_n(t,1)=0.
\]

Finally, $\zeta(1)=0$, $\zeta'(1)=-1/2$, and $u_0(t,1)=0$ imply
\[
\partial_sv_n(t,1)
=
-\frac12+\partial_sh_n(t,1)
=
-\frac12+o(1)
\qquad\text{as }t\downarrow0.
\]
Therefore
\[
\sigma_n^t
=
-c_n\partial_sv_n(t,1)
=
\frac{c_n}{2}+o(1)
\qquad\text{as }t\downarrow0,
\]
as claimed.
\end{proof}

As a consequence, we obtain the following.
\begin{lemma}\label{Lem_technical_2}
There exist $t_2>t_1>0$ so that
    \begin{align}
        \sigma_n^{t_1}\sigma_m^{t_2}- \sigma_m^{t_1}\sigma_n^{t_2}\neq 0 \quad \forall n,m\in \mathbb{N}_{\geq 2}, m\neq n
    \end{align}
    and, for $a(t):=\lim_{n\to +\infty}\frac{\sigma^t_n}{n}$,
    \begin{align}
        a(t_1)\sigma_m^{t_2}- \sigma_m^{t_1}a(t_2)\neq 0  \quad \forall m\in \mathbb{N}_{\geq 2}.
    \end{align}
\end{lemma}
\begin{proof}
    Fix $n>m\geq 2$. The function $J:=v_m-v_n$ satisfies
    \begin{align}
        \begin{cases}
            \left(\pder{}{t}-\mathcal{L}^n\right)J=(\mathcal{L}^m-\mathcal{L}^n)v_m=\frac{\eta_n-\eta_m}{s^2} v_m>0\\
            J(0,s)=0\\
            J(t,1)=0.
        \end{cases}
    \end{align}
    By comparison
    \begin{align}
        J>0 \quad \andd \quad \pder{J}{s}(t,1)<0
    \end{align}
    hence implying
    \begin{align}
        \pder{v_m}{s}(t,1)<\pder{v_n}{s}(t,1).
    \end{align}
    By \eqref{Eq_sigma_using_v_n} we obtain that for every $t>0$ and $n>m\geq 2$
    \begin{align}\label{App1_Lem_technical_2}
        \frac{\sigma_m^t}{c_m}>\frac{\sigma_n^t}{c_n}.
    \end{align}

    The next step consists in proving that $\sigma_n^t$ and $\sigma_m^t$ are not proportional for $n\neq m$. Suppose, by contradiction, that there exists $C\in \rr{}$ so that $\sigma^t_n=C\sigma^t_m$ for every $t>0$. By Lemma \ref{Lem_technical_1} we get $C=\frac{c_n}{c_m}$ and hence
    \begin{align}
        \frac{\sigma_n^t}{c_n}=\frac{\sigma_m^t}{c_m} \quad \forall t>0,
    \end{align}
    hence contradicting \eqref{App1_Lem_technical_2}. It follows that $\sigma_n^t$ and $\sigma_m^t$ are not proportional for $n\neq m$. In particular, since $\frac{\sigma_n^t}{\sigma_m^t}$ is not constant, for every $n>m\geq 2$, there exist $t_2^{m,n}>t_1^{m,n}>0$ so that
    \begin{align}
        \frac{\sigma_n^{t_1}}{\sigma_m^{t_1}}\neq \frac{\sigma_n^{t_2}}{\sigma_m^{t_2}}
    \end{align}
    i.e.
    \begin{align}
        \Sigma_{m,n}(t_1^{m,n},t_2^{m,n}):=\sigma_n^{t_1^{m,n}}\sigma_m^{t_2^{m,n}}- \sigma_m^{t_1^{m,n}}\sigma_n^{t_2^{m,n}}\neq 0.
    \end{align}
    Since, by Lemma \ref{Lem_technical_1}, the function $t\mapsto \sigma_k^t$ is analytic for every $k$, it follows that the function $\Sigma_{m,n}$ is analytic for every $n>m\geq 2$. Since $\Sigma_{m,n}(t_1^{m,n},t_2^{m,n})\neq 0$, then $\Sigma_{m,n}$ is a nonzero analytic function in two variables and hence its zero set
    \begin{align}
        \mathfrak{S}_{m,n}:=\{(t_1,t_2)\in (0,+\infty)\times (0,+\infty)\ :\ \Sigma_{m,n}(t_1,t_2)=0\}
    \end{align}
    is a countable union of closed sets with empty interior. Hence
    \begin{align}
        \mathfrak{S}:=\bigcup_{n>m\geq 2} \mathfrak{S}_{m,n}
    \end{align}
    is a countable union of sets with empty interior\footnote{The countable union of a family of closed sets with empty interior may not be closed but has empty interior.}. In particular
    \begin{align}
        \left((0,+\infty)\times (0,+\infty)\right)\setminus \mathfrak{S}\neq \emptyset
    \end{align}
    and it is dense in $(0,+\infty)\times (0,+\infty)$, hence implying that there exist $t_2>t_1>0$ so that
    \begin{align}
        (t_1,t_2)\notin \mathfrak{S}_{m,n}\quad \forall n\neq m,\ n>m\geq 2
    \end{align}
    implying that
    \begin{align}
        \Sigma_{m,n}(t_1,t_2)\neq 0 \quad \forall n\neq m,\ n>m\geq 2.
    \end{align}

    Lastly, since by Proposition \ref{Prop_properties_spectrum} and \cite{Sa04} we have
    \begin{align}
        a(t)=\lim_{n\to +\infty} \frac{\sigma_n^t}{n}=-\pder{u_0}{s}(t,1)=\frac{1}{\sqrt{\pi t}}+O(1),
    \end{align}
    by Lemma \ref{Lem_technical_1} we get
    \begin{align}
        \lim_{t\to 0} \frac{\sigma_m^t}{a(t)}=0 \quad \forall m\geq 2
    \end{align}
    while $\frac{\sigma_m^t}{a(t)}>0$ for every $t>0$. So $t\mapsto\sigma_n^t$ and $a(t)$ are not proportional. Arguing as in the previous case
    \begin{align}
        \mathfrak{S}_{m,\infty}:=\{(t_1,t_2)\in (0,+\infty)\times (0,+\infty)\ :\ a(t_1)\sigma_m^{t_2}-\sigma_m^{t_1}a(t_2)=0\}
    \end{align}
    is a countable union of closed sets with empty interior, implying that
    \begin{align}
        \mathfrak{S}_\infty:=\bigcup_{m\geq 2}\mathfrak{S}_{m,\infty}\cup \mathfrak{S}
    \end{align}
    is a countable union of sets with empty interior. As before, there exist $t_2>t_1>0$ so that
    \begin{align}
        \Sigma_{m,n}(t_1,t_2)\neq 0 \quad \forall m\neq n,\ n>m\geq 2 \quad \quad \andd \quad \quad a(t_1)\sigma_m^{t_2}-\sigma_m^{t_1}a(t_2) \neq 0\quad  \forall m\geq 2.
    \end{align}
\end{proof}

%%%%%%%%%%%%%%%%%%%%%%%%%%%%%%%%%%%%%%%%%%%%%%%%%%%%%%%%%%%%%%%%%%%%%%%%%%%%%%%%
%%%%%%%%%%%%%%%%%%%%%%%%%%%%%%%%%%%%%%%%%%%%%%%%%%%%%%%%%%%%%%%%%%%%%%%%%%%%%%%%
%%%%%%%%%%%%%%%%%%%%%%%%%%%%%%%%%%%%%%%%%%%%%%%%%%%%%%%%%%%%%%%%%%%%%%%%%%%%%%%%
%%%%%%%%%%%%%%%%%%%%%%%%%%%%%%%%%%%%%%%%%%%%%%%%%%%%%%%%%%%%%%%%%%%%%%%%%%%%%%%%
%%%%%%%%%%%%%%%%%%%%%%%%%%%%%%%%%%%%%%%%%%%%%%%%%%%%%%%%%%%%%%%%%%%%%%%%%%%%%%%%
%%%%%%%%%%%%%%%%%%%%%%%%%%%%%%%%%%%%%%%%%%%%%%%%%%%%%%%%%%%%%%%%%%%%%%%%%%%%%%%%
%%%%%%%%%%%%%%%%%%%%%%%%%%%%%%%%%%%%%%%%%%%%%%%%%%%%%%%%%%%%%%%%%%%%%%%%%%%%%%%%
%%%%%%%%%%%%%%%%%%%%%%%%%%%%%%%%%%%%%%%%%%%%%%%%%%%%%%%%%%%%%%%%%%%%%%%%%%%%%%%%
%%%%%%%%%%%%%%%%%%%%%%%%%%%%%%%%%%%%%%%%%%%%%%%%%%%%%%%%%%%%%%%%%%%%%%%%%%%%%%%%
%%%%%%%%%%%%%%%%%%%%%%%%%%%%%%%%%%%%%%%%%%%%%%%%%%%%%%%%%%%%%%%%%%%%%%%%%%%%%%%%
%%%%%%%%%%%%%%%%%%%%%%%%%%%%%%%%%%%%%%%%%%%%%%%%%%%%%%%%%%%%%%%%%%%%%%%%%%%%%%%%
%%%%%%%%%%%%%%%%%%%%%%%%%%%%%%%%%%%%%%%%%%%%%%%%%%%%%%%%%%%%%%%%%%%%%%%%%%%%%%%%
%%%%%%%%%%%%%%%%%%%%%%%%%%%%%%%%%%%%%%%%%%%%%%%%%%%%%%%%%%%%%%%%%%%%%%%%%%%%%%%%

\section{Bifurcation argument}\label{sec_bifurcation}

In the notation introduced in the previous sections, our aim is to obtain a domain $B_\phi$ that bifurcates from the branch of trivial solutions, providing a non-trivial perturbation of the geodesic ball $B_1$ which supports a solution to Problem \ref{Problema}. 

Problem \ref{Problema} is naturally associated with the study of the following operator
\begin{align}
    \widetilde{H}_\gamma^{t_1,t_2}:\mathcal{U} &\to C^{1,\alpha}(\sss^{N-1})\\
    \phi & \mapsto \pder{u_\phi}{\nu_\phi}(t_1,\cdot)-\gamma \pder{u_\phi}{\nu_\phi}(t_2,\cdot).
\end{align}
In the present section, when there is no risk of confusion, we may drop the superscript $t_1,t_2$: $\widetilde{H}_\gamma=\widetilde{H}_\gamma^{t_1,t_2}$. 

\subsection{Simplified problem} Given a measurable function $f:\sss^{N-1}\to \rr{}$, we denote by $Pf$ the projection of $f$ onto the set of zero-mean functions, i.e.,
\begin{align}
    Pf:=f-\fint_{\sss^{N-1}} f\ \dint{\sigma}.
\end{align}
Denoting
\begin{align}
    G_\gamma:=P(\widetilde{H}_\gamma)
\end{align}
we have that
\begin{align}
    \widetilde{H}_\gamma(\phi)\equiv c \quad \Leftrightarrow \quad G_\gamma(\phi)=0
\end{align}
Moreover, since $[D_\phi,P]=0$, we have that the linearization of $G_\gamma$ is given by
\begin{align}
    \mathbb{M}_\gamma:=D_{\phi}\Big|_{\phi\equiv 0} G_\gamma=P\left(D_{\phi}\Big|_{\phi\equiv 0} \widetilde{H}_\gamma\right)=P\left(\mathbb{L}^{t_1}-\gamma \mathbb{L}^{t_2}\right),
\end{align}
where $\mathbb{L}^t$ is the linearization of the operator
\begin{align}
    H^t:\phi \mapsto \pder{u_\phi}{\nu_\phi}(t,1,\cdot)
\end{align}
defined in the previous section.

Lastly, we observe that since every non-constant spherical harmonic $w_n$ has zero average, it follows that
\begin{align}
    Pw_n=w_n
\end{align}
and hence the spherical harmonics are also eigenfunctions of $\mathbb{M}$
\begin{align}
    \mathbb{M}_\gamma[w_n]&=P\left(\mathbb{L}^{t_1}[w_n]-\gamma \mathbb{L}^{t_2}[w_n]\right)\\
    &=P\left(\left(\sigma_n^{t_1}-\gamma \sigma_{n}^{t_2}\right)w_n\right)\\
    &=\left(\sigma_n^{t_1}-\gamma \sigma_{n}^{t_2}\right)w_n\\
    &=:\mu_n^\gamma w_n.
\end{align}

\begin{remark}
In what follows, the times $t_2>t_1>0$ are fixed as in Lemma \ref{Lem_technical_2}.
\end{remark}

\begin{proposition}\label{Prop_properties_spectrum_2}
     For every $m\in \mathbb{N}$, $m\geq 2$, let us denote
    \begin{align}
        \gamma_m:=\frac{\sigma_m^{t_1}}{\sigma_m^{t_2}}.
    \end{align}
    The following properties hold
    \begin{enumerate}
        \item for every $m\in \mathbb{N}$, $m\geq 2$, the following limit exists
        \begin{align}
           l_m:=\lim_{n\to +\infty} \frac{\mu_n^{\gamma_m}}{n} \in \rr{}\setminus \{0\};
        \end{align}

        \item for every $n\geq 2$, $\mu^{\gamma_m}_n=0$ if and only if $n=m$.
    \end{enumerate}
\end{proposition}
\begin{proof}\ 
    \begin{enumerate}
        \item We have that
        \begin{align}
            \frac{\sigma_n^{t_1}-\frac{\sigma_m^{t_1}}{\sigma_m^{t_2}}\sigma_n^{t_2}}{n}=\frac{1}{\sigma_m^{t_2}} \left[\frac{\sigma_n^{t_1}}{n}\sigma_m^{t_2}-\sigma_m^{t_1}\frac{\sigma_n^{t_2}}{n}\right]
        \end{align}
        and by Proposition \ref{Prop_properties_spectrum} and Lemma \ref{Lem_technical_2} we get
        \begin{align}
            l_m &=\frac{a(t_1)\sigma_m^{t_2}-\sigma_m^{t_1}a(t_2)}{\sigma_m^{t_2}}\in \rr{}\setminus\{0\}.
        \end{align}

        \item It is a direct consequence of Lemma \ref{Lem_technical_2}, since
        \begin{align}
            \mu^{\gamma_m}_n=\frac{\sigma_n^{t_1}\sigma_m^{t_2}- \sigma_m^{t_1}\sigma_n^{t_2}}{\sigma_m^{t_2}}.
        \end{align}
    \end{enumerate}
\end{proof}

\subsection{Functional setting}
Let $\mathfrak{G}:=O(N-1)\times O(1)\leq O(N)$. As in \cite{FMW18}, we say that a continuous function $f:\sss^{N-1}\to \rr{}$ is \textit{axially symmetric} if
\begin{align}
    f\circ A=f \quad \forall A\in \mathfrak{G}.
\end{align}
Writing $x=(x_1,...,x_N)\in \rr{N}$, we say that a continuous function $f:\sss^{N-1}\to \rr{}$ is \textit{even} if
\begin{align}
    f((x_1,...,x_N))=f((x_1,...,-x_N)).
\end{align}
We stress that, in our terminology, a function $f$ is axially symmetric if and only if it is both even and invariant under the action of the group $O(N-1)\times SO(1)$.

It is well known\footnote{See for instance \cite{FMW18}, page 3} that for every $j\in \mathbb{N}$ there exists a unique $L^2$-normalized spherical harmonic $\omega_{j}$ of degree $j$ that is invariant under the action of $O(N-1)\times SO(1)$. Among them, the only axially symmetric spherical harmonics are those of even degree.

We denote
\begin{itemize}
    \item $\mathcal{F}:=\{\omega_{2j}\}_{j\geq 1}$;
    
    \item $S_1:=\overline{\textnormal{Span}_{\rr{}}\mathcal{F}}^{\norm{\cdot}{C^{1,\alpha}}}$ and $S_2:=\overline{\textnormal{Span}_{\rr{}}\mathcal{F}}^{\norm{\cdot}{C^{2,\alpha}}}$;

    \item for every $k\in \mathbb{N}$
    \begin{align}
    \mathcal{H}^k:=\overline{\textnormal{Span}_{\rr{}}\mathcal{F}}^{\norm{\cdot}{H^k}},
    \end{align}
    where $\mathcal{H}^0$ endowed with the inner scalar product
    \begin{align}
        (u,v)_{\mathcal{H}^0}:=\int_{\sss^{N-1}} uv\ \dint{\sigma}
    \end{align}

    \item for every $j\in \mathbb{N}$, $j\geq 1$,
    \begin{align}
        V^{2j}:=\textnormal{Span}_{\rr{}}\{\omega_{2j}\} \subset \cap_k \mathcal{H}^k;
    \end{align}

    \item for every $j\in \mathbb{N}$, $j\geq 1$,
    \begin{align}
        P_{2j}:\mathcal{H}^0\to \mathcal{H}^0 \quad \textnormal{the $\mathcal{H}^0$-orthogonal projection on $V^{2j}$};
    \end{align}

    \item for every $j,k\in \mathbb{N}$, $j\geq 1$,
    \begin{align}
        W_k^{2j}:=(V^{2j})^{\bot_{\mathcal{H}^0|_{\mathcal{H}^k}}}=\{v\in \mathcal{H}^k\ :\ P_{2j} v=0\},
    \end{align}
    the $\mathcal{H}^0$-orthogonal complement of $V^{2j}$ in $\mathcal{H}^k$.
\end{itemize}

\begin{lemma}
    For every $\gamma>0$ the following inclusion holds
    \begin{align}
        G_\gamma(\mathcal{U}\cap S_2)\subseteq S_1.
    \end{align}
\end{lemma}
\begin{proof}
First, let
\begin{align}
\phi\in\mathcal U\cap\operatorname{Span}_{\mathbb R}\mathcal F.
\end{align}
Then $\phi$ is smooth and invariant under the action of $\mathfrak G=O(N-1)\times O(1)$. By the invariance of the heat equation under isometries and the uniqueness of the heat flow, the operator $\widetilde H_\gamma$ is equivariant with respect to the action of $\mathfrak G$. Since the projection $P$ also commutes with this action, $G_\gamma(\phi)=P(\widetilde H_\gamma(\phi))$ is $\mathfrak G$-invariant.

Moreover, since the perturbed domain is smooth and $t_1,t_2>0$, standard parabolic regularity implies that
\begin{align}
G_\gamma(\phi)\in C^\infty(\mathbb S^{N-1}).
\end{align}
By definition of $P$, this function has zero mean. Therefore, its spherical harmonic expansion involves only the $\mathfrak G$-invariant spherical harmonics of positive even degree, i.e., the elements of $\mathcal{F}$. Since $G_\gamma(\phi)$ is smooth, the partial sums of this expansion converge to it in $C^{1,\alpha}(\sss^{N-1})$. So, $G_\gamma(\phi)\in S_1$.

Now let $\phi\in\mathcal{U}\cap S_2$ be arbitrary. By the definition of $S_2$, there exists a sequence $\{\phi_n\}_n\subset \text{Span}_{\rr{}}\mathcal{F}$ such that
\begin{align}
\phi_n\longrightarrow\phi \quad\inn C^{2,\alpha}(\sss^{N-1}).
\end{align}
Since $\phi\in\mathcal{U}$ and $\mathcal{U}$ is open in the $C^{2,\alpha}$-topology, for every $n$ big enough we have $\phi_n\in\mathcal{U}$. By the first part of the proof, $G_\gamma(\phi_n)\in S_1$ for all sufficiently large $n$. Furthermore, Lemma \ref{Lem_regularity temperature and flow} implies that $G_\gamma:\mathcal{U}\to C^{1,\alpha}(\sss^{N-1})$ is continuous. Hence
\begin{align}
G_\gamma(\phi_n)\longrightarrow G_\gamma(\phi)
\quad\text{in }C^{1,\alpha}(\sss^{N-1}).
\end{align}
Since $S_1$ is closed in $C^{1,\alpha}(\sss^{N-1})$, we conclude that $G_\gamma(\phi)\in S_1$.
\end{proof}

\begin{remark}\label{Rmk_characterization_H_k}
    Observe that $\mathcal{H}^k$ can be characterized as the subspace of functions $v\in \mathcal{H}^0$ such that
    \begin{align}
        \sum_{j\geq 1} (1+4j^2)^k (P_{2j} v, P_{2j} v)_{\mathcal{H}^0}<+\infty.
    \end{align}
\end{remark}

\begin{proposition}\label{Prop_functional_properties}
For every fixed $m\in \mathbb{N}$, $m\geq 1$, the linear map
\begin{align}
    \mathbb{M}_{\gamma_{2m}}^{S_2}:=\mathbb{M}_{\gamma_{2m}}\Big|_{S^2}:S_2\to S_1
\end{align}
extends to a continuous linear map
\begin{align}
    \mathbb{M}_{\gamma_{2m}}^{S_2}:\mathcal{H}^2 &\to \mathcal{H}^1\\
    w&\mapsto \sum_{j\geq 1} \mu_{2j}^{\gamma_{2m}} P_{2j} w.
\end{align}
Moreover, the following map is an isomorphism
\begin{align}
    \mathbb{M}_{\gamma_{2m}}^{S_2}:W_2^{2m}\to W_1^{2m}.
\end{align}
\end{proposition}
\begin{proof} Fixed $w\in \mathcal{H}^2$, by Remark \ref{Rmk_characterization_H_k} we have
    \begin{align}
        \sum_{j\geq 1} (1+4j^2)^2 (P_{2j}w, P_{2j}w)<+\infty.
    \end{align}
    Hence, by Proposition \ref{Prop_properties_spectrum_2}, point (1),
    \begin{align}
        \sum_{j\geq 1} (1+4j^2) & \left(P_{2j} \mathbb{M}_{\gamma_{2m}}^{S_2}w, P_{2j} \mathbb{M}_{\gamma_{2m}}^{S_2}w\right)_{\mathcal{H}^0}\\
        &=\sum_{j\geq 1} (1+4j^2) (\mu_{2j}^{\gamma_{2m}})^2 \left(P_{2j} w, P_{2j} w\right)_{\mathcal{H}^0}\\
        &\leq \sum_{j\geq 1} (1+4j^2) E_{2m}^2 4j^2 \left(P_{2j} w, P_{2j} w\right)_{\mathcal{H}^0}\\
        &\leq \sum_{j\geq 1} (1+4j^2)^2 E_{2m}^2 \left(P_{2j} w, P_{2j} w\right)_{\mathcal{H}^0}\\
        &<+\infty,
    \end{align}
    implying that $\mathbb{M}_{\gamma_{2m}}^{S_2}w\in \mathcal{H}^1$. Hence, the map
    \begin{align}
        \mathbb{M}_{\gamma_{2m}}^{S_2}:\mathcal{H}^2 &\to \mathcal{H}^1\\
        w&\mapsto \sum_{j} \mu_{2j}^{\gamma_{2m}} P_{2j} w.
    \end{align}
    defines a continuous linear operator. Since on any finite linear combination of elements of $\mathcal{F}$ this operator coincides with 
    \begin{align}
        \mathbb{M}_{\gamma_{2m}}^{S_2}:=\mathbb{M}_{\gamma_{2m}}\Big|_{S^2}:S_2\to S_1
    \end{align}
    and since $\mathcal{F}$ is dense both in $S_2$ and $H_2$, the claimed extension follows by continuity.

    To prove injectivity, fix $w\in W^{2m}_2$ so that $\mathbb{M}_{\gamma_{2m}}^{S_2}[w]=0$. Then, for every $i\geq 1$
    \begin{align}
        0&=P_{2i}\left(\mathbb{M}_{\gamma_{2m}}^{S_2}\left[w\right]\right)\\
        &=P_{2i} \left(\sum_{j\geq 1} \mu_{2j}^{\gamma_{2m}} P_{2j} w\right)\\
        &=\mu_{2i}^{\gamma_{2m}} P_{2i} w.
    \end{align}
    By Proposition \ref{Prop_properties_spectrum_2}, if $i\neq m$, then $P_{2i} w=0$, implying that $w\bot w_{2i}$ for every $i\neq m$ and hence that $w\in \textnormal{Span}_{\rr{}}\{\omega_{2m}\}\cap W^{2m}_2=\{0\}$, providing the injectivity of $\mathbb{M}_{\gamma_{2m}}^{S_2}:W_2^{2m}\to W_1^{2m}$.

    To prove surjectivity, fix $f\in W^{m}_1$, which can be written as
    \begin{align}
        f=\sum_{\tiny{\begin{array}{c}j\geq 1,\\ j\neq m\end{array}}} f_{2j} \omega_{2j} \quad \inn W^{2m}_1
    \end{align}
    for certain coefficients $f_{2j}=(f,\omega_{2j})_{\mathcal{H}^0}$. We define
    \begin{align}
        w_f:=\sum_{\tiny{\begin{array}{c}j\geq 1,\\ j\neq m\end{array}}} \frac{f_{2j}}{\mu_{2j}^{\gamma_{2m}}}\omega_{2j}.
    \end{align}
    Observe that, thanks to Proposition \ref{Prop_properties_spectrum_2}, there exists $K_{2m}>0$ so that
    \begin{align}
        |\mu_{2j}^{\gamma_{2m}}|\geq K_{2m} (1+2j) \quad \forall j\geq 1, j\neq m.
    \end{align}
    It follows that
    \begin{align}
        \sum_{\tiny{\begin{array}{c}j\geq 1,\\ j\neq m\end{array}}} (1+4j^2)^2 \left(\frac{f_{2j}}{\mu_{2j}^{\gamma_{2m}}}\right)^2 & \leq  \sum_{\tiny{\begin{array}{c}j\geq 1,\\ j\neq m\end{array}}} (1+4j^2)^2 \frac{f_{2j}^2}{K_{2m}^2 (1+2j)^2}\\
        &\leq  \sum_{\tiny{\begin{array}{c}j\geq 1,\\ j\neq m\end{array}}} (1+4j^2)^2 \frac{f_{2j}^2}{K_{2m}^2 (1+4j^2)}\\
        &=\sum_{\tiny{\begin{array}{c}j\geq 1,\\ j\neq m\end{array}}} (1+4j^2) \frac{f_{2j}^2}{K_{2m}^2}\\
        &<+\infty,
    \end{align}
    where the last inequality follows by the fact that $f\in W^{2m}_1$ and Remark \ref{Rmk_characterization_H_k}. By the same remark, we get $w_f\in W_2^{2m}$. Moreover
    \begin{align}
        \mathbb{M}_{\gamma_{2m}}^{S_2}[w_f]&=\sum_{k\geq 1} \mu_{2k}^{\gamma_{2m}} P_{2k} \left(\sum_{\tiny{\begin{array}{c}j\geq 1,\\ j\neq m\end{array}}} \frac{f_{2j}}{\mu_{2j}^{\gamma_{2m}}}\omega_{2j}\right)\\
        &=\sum_{\tiny{\begin{array}{c}k\geq 1,\\ k\neq m\end{array}}} \mu_{2k}^{\gamma_{2m}} \frac{f_{2k}}{\mu_{2k}^{\gamma_{2m}}}\omega_{2k}\\
        &=\sum_{\tiny{\begin{array}{c}k\geq 1,\\ k\neq m\end{array}}} f_{2k} \omega_{2k}\\
        &=f.
    \end{align}
    Hence the operator $\mathbb{M}_{\gamma_{2m}}^{S_2}:W_2^{2m}\to W_1^{2m}$ is surjective and thus defines an isomorphism.
\end{proof}

As a consequence, we get

\begin{corollary}\label{Cor_M_mapping_properties}
The following properties hold
    \begin{enumerate}
        \item $\textnormal{ker}(\mathbb{M}_{\gamma_{2m}}^{S_2}:S_2\to S_1)=\textnormal{Span}_{\rr{}}\{\omega_{2m}\}$;
        \item $\textnormal{Im}(\mathbb{M}_{\gamma_{2m}}^{S_2}:S_2\to S_1)=\{v\in S_1\ :\ P_{2m} v=0\}$;
        \item $\left(\pder{}{\gamma}\Big|_{\gamma=\gamma_{2m}} \mathbb{M}_\gamma^{S_2}\right)[\omega_{2m}] \notin \textnormal{Im}(\mathbb{M}_{\gamma_{2m}}^{S_2})$.
    \end{enumerate}
\end{corollary}
\begin{proof}
     By Proposition \ref{Prop_properties_spectrum_2}, we know that $\mathbb{M}_{\gamma_{2m}}^{S_2}[\omega_{2m}]=0$. By Proposition \ref{Prop_functional_properties}, we know that $\mathbb{M}_{\gamma_{2m}}^{S_2}:W_2^{2m}\to W_1^{2m}$ is an isomorphism. These two facts imply $(1)$.
     
     For $(2)$, let $f\in S_1$ so that $P_{2m} f=0$: by Proposition \ref{Prop_functional_properties} there exists $w_f\in W^{2m}_2$ so that $\mathbb{M}_{\gamma_{2m}}^{S_2}[w_f]=f$. By Proposition \ref{prop_regularity_II}, we have $w_f\in S_2$.

     For $(3)$ just observe that
     \begin{align}
         \pder{}{\gamma} \mathbb{M}_\gamma^{S_2}=-P\left(\mathbb{L}^{t_2}\right)
     \end{align}
     which implies
     \begin{align}
         \left(\pder{}{\gamma}\Big|_{\gamma=\gamma_{2m}} \mathbb{M}_\gamma^{S_2}\right)[\omega_{2m}]&=-P\left(\mathbb{L}^{t_2}\right)[\omega_{2m}]\\
         &=-\sigma_{2m}^{t_2} \omega_{2m} \notin \textnormal{Im}(\mathbb{M}_{\gamma_{2m}}^{S_2}).
     \end{align}
\end{proof}

\subsection{Proof of Theorem \ref{Thm_Main}}
Let us fix $m\geq 1$ and consider the operator
\begin{align}
    \mathcal{G}:\mathcal{O}:=\left\{(\gamma,\phi)\in (0,+\infty)\times S_2\ :\ \phi> -\frac{1}{\chi^*} \right\}&\to S_1\\
    (\gamma, \phi)&\mapsto G_\gamma(\phi)-G_\gamma(0).
\end{align}
Clearly, $\mathcal{G}(\gamma,0)=0$ for every $\gamma>0.$ Moreover
\begin{align}
    \left(D_\phi\Big|_{\phi=0} \mathcal{G}\right)(\lambda,0)=\left(D_\phi\Big|_{\phi\equiv 0} G_\lambda\right)=\mathbb{M}_\gamma^{S_2} \in \mathcal{L}(S_2,S_1).
\end{align}
By Corollary \ref{Cor_M_mapping_properties}, we can apply Theorem \ref{Thm_CRBifurcation} to $\mathcal{G}$ acting on $\mathcal{O}$ and with
\begin{align}
    \mathcal{C}:=W^{2m}_2\cap S_2, \quad \gamma_*=\gamma_{2m} \quad \andd \quad w_*=w_{2m}
\end{align}
getting the existence of a continuous curve
\begin{align}
    \Gamma:(-\epsilon,\epsilon)&\to (\rr{}\times \mathcal{C})\cap \mathcal{O}\\ s&\mapsto (\gamma(s),w(s))
\end{align}
such that
\begin{enumerate}
    \item $\Gamma(0)=(\gamma_{2m},0)$;
    \item $(\gamma(s),s(w_{2m}+w(s)))\in \rr{}\times \mathcal{O}$ for every $s\in(-\epsilon,\epsilon)$ ;
    \item $\mathcal{G}(\gamma(s),s(w_{2m}+w(s)))=0$ for every $s\in(-\epsilon,\epsilon)$;
    \item there exists a neighborhood of $(\gamma_{2m},0)$ in $\rr{}\times X$ where every nontrivial solution to $\mathcal{G}(\gamma,\phi)=0$ (i.e. that is not of the form $(\gamma,0)$) is an element of $\{(\gamma(s),s(w_{2m}+w(s)))\ :\ s\in (-\epsilon,\epsilon)\}$.
\end{enumerate}
Hence, for every $s\in (-\epsilon,\epsilon)$
\begin{align}
    G_{\gamma(s)}(s(w_{2m}+w(s)))=\mathcal{G}(\gamma(s),s(w_{2m}+w(s)))=0.
\end{align}
By definition of $G_\gamma$, since $P(f)=0$ if and only if $f$ is constant, it follows that for every $s\in (-\epsilon,\epsilon)$ there exists a constant $c(s)$ such that
\begin{align}
    \pder{u_{s(w_{2m}+w(s))}}{\nu_{s(w_{2m}+w(s))}}(t_1,\cdot)-\gamma(s)\pder{u_{s(w_{2m}+w(s))}}{\nu_{s(w_{2m}+w(s))}}(t_2,\cdot)=c(s).
\end{align}
By the invariance of Problem \ref{Problema} with respect to isometries, it follows that for every $s\in (-\epsilon,\epsilon)$ the Euclidean domain $B_{s(w_{2m}+w(s))}$ supports a solution to Problem \ref{Problema}.

It remains to check that the domains obtained for $s\neq0$ are not Euclidean balls. By construction $s(w_{2m}+w(s))$ is invariant under the action of $O(N-1)\times O(1)$ and hence $B_{s(w_{2m}+w(s))}$ is invariant under the same action. Suppose, by contradiction, that there exists $s\neq 0$ such that $B_{s(w_{2m}+w(s))}$ is a geodesic ball, by the invariance of $B_{s(w_{2m}+w(s))}$ with respect to the action of $O(N-1)\times O(1)$, it follows that its center is fixed and it has to be the origin. Hence, ${s(w_{2m}+w(s))}$ has to be constant on $\mathbb S^{N-1}$. On the other hand, by construction
\begin{align}
    P_{2m}(s(w_{2m}+w(s)))=s P_{2m}w_{2m}+sP_{2m}w(s)=sw_{2m}\neq 0,
\end{align}
because $w(s)\in W_2^m$ and hence $P_{2m}w(s)=0$. Thus $s(w_{2m}+w(s))$ is not constant, leading to a contradiction. So, for every $s\neq0$ sufficiently small, $B_{s(w_{2m}+w(s))}$ is not isometric to a Euclidean geodesic ball. In conclusion, $(-\epsilon,\epsilon)\ni s\mapsto \mathcal{F}_m(s):=B_{s(w_{2m}+w(s))}$ provide the claimed families.

%%%%%%%%%%%%%%%%%%%%%%%%%%%%%%%%%%%%%%%%%%%%%%%%%%%%%%%%%%%%%%%%%%%%%%%%%%%%%%%%
%%%%%%%%%%%%%%%%%%%%%%%%%%%%%%%%%%%%%%%%%%%%%%%%%%%%%%%%%%%%%%%%%%%%%%%%%%%%%%%%
%%%%%%%%%%%%%%%%%%%%%%%%%%%%%%%%%%%%%%%%%%%%%%%%%%%%%%%%%%%%%%%%%%%%%%%%%%%%%%%%
%%%%%%%%%%%%%%%%%%%%%%%%%%%%%%%%%%%%%%%%%%%%%%%%%%%%%%%%%%%%%%%%%%%%%%%%%%%%%%%%
%%%%%%%%%%%%%%%%%%%%%%%%%%%%%%%%%%%%%%%%%%%%%%%%%%%%%%%%%%%%%%%%%%%%%%%%%%%%%%%%
%%%%%%%%%%%%%%%%%%%%%%%%%%%%%%%%%%%%%%%%%%%%%%%%%%%%%%%%%%%%%%%%%%%%%%%%%%%%%%%%
%%%%%%%%%%%%%%%%%%%%%%%%%%%%%%%%%%%%%%%%%%%%%%%%%%%%%%%%%%%%%%%%%%%%%%%%%%%%%%%%
%%%%%%%%%%%%%%%%%%%%%%%%%%%%%%%%%%%%%%%%%%%%%%%%%%%%%%%%%%%%%%%%%%%%%%%%%%%%%%%%
%%%%%%%%%%%%%%%%%%%%%%%%%%%%%%%%%%%%%%%%%%%%%%%%%%%%%%%%%%%%%%%%%%%%%%%%%%%%%%%%
%%%%%%%%%%%%%%%%%%%%%%%%%%%%%%%%%%%%%%%%%%%%%%%%%%%%%%%%%%%%%%%%%%%%%%%%%%%%%%%%
%%%%%%%%%%%%%%%%%%%%%%%%%%%%%%%%%%%%%%%%%%%%%%%%%%%%%%%%%%%%%%%%%%%%%%%%%%%%%%%%
%%%%%%%%%%%%%%%%%%%%%%%%%%%%%%%%%%%%%%%%%%%%%%%%%%%%%%%%%%%%%%%%%%%%%%%%%%%%%%%%
%%%%%%%%%%%%%%%%%%%%%%%%%%%%%%%%%%%%%%%%%%%%%%%%%%%%%%%%%%%%%%%%%%%%%%%%%%%%%%%%

\appendix

\section{Some technical tools}\label{sec_Appendix_0}

\subsection{Radiality in the isoparametric case}

\begin{proof}[Proof of Proposition \ref{prop_radiality_isoparametric}]
Suppose first that $\overline{\Omega}:=\sqcup_{r\in I}\Sigma_r$ is homogeneous, that is, every leaf of the isoparametric foliation of $\overline{\Omega}$ is homogeneous with respect to the same subgroup $G\leq \text{Isom}(M,g)$. In paritcular, the action of $G$ on each leaf $\Sigma_r$ is transitive. Hence, fixed leaf $\Sigma_r$ and any pair of points $p,q\in \Sigma_r$, there exists $R\in G$ such that $R(q)=p$. By the invariance of the Dirichlet heat kernel with respect to the action of isometries, it follows that
\begin{align}
    u(t,q)=u(t,Rq)=u(t,p).
\end{align}
By the arbitrariness of $p,q\in \Sigma_r$ it follows that $u(t,\cdot)$ is constant on $\Sigma_r$ for every $t\geq 0$.

We now consider the case where the regular leaves are compact, not requiring homogeneity. For $p\in\Omega$, let $\Sigma(p)$ denote the leaf containing $p$, and define the averaging operator
\begin{align}
    \mathcal A[f](p):=\fint_{\Sigma(p)} f\ \textnormal{d}\sigma.
\end{align}
By \cite[Proposition 13]{Sa18}, the averaging operator commutes with the Laplace--Beltrami operator:
\begin{align}
    [\mathcal A,\Delta^g]=0.
\end{align}
Consequently,
\begin{align}
    \widetilde u:=\mathcal A[u]
\end{align}
satisfies the same Cauchy--Dirichlet problem as $u$. Indeed, $\widetilde u=1$ on $\{0\}\times\Omega$ and $\widetilde u=0$ on $(0,+\infty)\times\partial\Omega$, where the initial trace is intended in the $L^2$ norm. 

Set \(w:=u-\mathcal Au\). Since \(w\) satisfies the heat equation with homogeneous Dirichlet boundary conditions, integration by parts yields
\[
\frac12\frac{d}{dt}\|w(t)\|_{L^2(\Omega)}^2
=-\|\nabla w(t)\|_{L^2(\Omega)}^2\leq0
\qquad(t>0).
\]
Consequently, for every \(0<\tau<t\),
\begin{equation}\label{nome}
\begin{aligned}
\|w(t)\|_{L^2(\Omega)}
\leq\|w(\tau)\|_{L^2(\Omega)}
&=\|(u(\tau)-1)-\mathcal A(u(\tau)-1)\|_{L^2(\Omega)}\\
&\leq \|u(\tau)-1\|_{L^2(\Omega)}
+\|\mathcal A(u(\tau)-1)\|_{L^2(\Omega)}
\leq 2\|u(\tau)-1\|_{L^2(\Omega)},
\end{aligned}
\end{equation}
where the last inequality follows from the coarea formula as follows:
\[
\begin{aligned}
\|\mathcal A(u(\tau)-1)\|_{L^2(\Omega)}^2
&=\int_0^R|\Sigma_r|
\left|\fint_{\Sigma_r} u(\tau)-1\,dS\right|^2dr\\
&\leq\int_0^R|\Sigma_r|
\fint_{\Sigma_r}|u(\tau)-1|^2\,dS\,dr
=\|u(\tau)-1\|_{L^2(\Omega)}^2.
\end{aligned}
\]
Taking now $\tau\to 0$ in \eqref{nome}, we obtain \(u=\mathcal Au\) for every \(t>0\).

As a result, $u$ is constant along every leaf of the isoparametric foliation.

In both cases, $u$ is therefore radial. In particular, its normal derivative is constant on each boundary leaf $\Sigma_r$, so that
\begin{align}
    \pder{u}{\nu}(t,p)=b_r(t) \quad \forall (t,p)\in(0,+\infty)\times\Sigma_r,
\end{align}
for a suitable smooth function $b_r$.
\end{proof}

\subsection{Convergence of $M_n$}\label{subsec_1_Appendix_0}
The present subsection aims to prove the following result.

\begin{lemma}\label{Lem_M_n->0}
    Let $z_n$ be the solution to \eqref{z_n eq}. For every \(t>0\), there exists \(C_t>0\) such that, for every \(n\ge1\),
\[
|z_n(t,s)-\psi(t)s^n|
\le \frac{C_t}{n(n+N-2)}(1-s^n)
\qquad(0<s<1).
\]
Consequently, for every \(s_0\in(0,1)\),
\[
M_n:=\sup_{s_0<s<1}
\frac{|z_n(t,s)-\psi(t)s^n|}{1-s^n}
=O_t(n^{-2})\quad \text{as } n\to \infty,
\]
uniformly in \(s_0\).
\end{lemma}
\begin{proof}
Fix \(t_0>0\). Since \(\mathcal{L}^n(s^n)=0\), the difference
\[
g_n(t,s):=z_n(t,s)-\psi(t)s^n
\]
vanishes at both spatial endpoints and satisfies
\[
(\partial_t-\mathcal{L}^n)g_n(t,s)=-\psi'(t)s^n.
\]
To give it zero initial data on the positive-time strip \([t_0/2,t_0]\), set
\[
\theta(t):=\frac{2t}{t_0}-1,\qquad v_n(t,s):=\theta(t)g_n(t,s).
\]
Then
\[
(\partial_t-\mathcal{L}^n)v_n(t,s)
=\frac{2}{t_0}g_n(t,s)-\theta(t)\psi'(t)s^n.
\]
By the mode comparison, \(|z_n|\le |z_1|\). Since \(z_1,\psi,\psi'\) are bounded on $[t_0/2,t_0]\times[0,1]$, then 
\[
\bigl|(\partial_t-\mathcal{L}^n)v_n\bigr|\le C_{t_0}\quad \onn [t_0/2,t_0]\times[0,1]
\] for some \(C_{t_0}>0\) independent of \(n\).\\
Take a stationary barrier \(B_n(s):=C_{t_0}(1-s^n)/\eta_n\). The same identity \(\mathcal{L}^n(s^n)=0\) gives
\[
-\mathcal{L}^n B_n=\frac{C_{t_0}}{s^2}\ge C_{t_0}.
\]
Therefore \((\partial_t-\mathcal{L}^n)(\pm v_n-B_n)\le0\). Both functions are nonpositive at the spatial endpoints and at \(t=t_0/2\), where \(v_n=0\). Applying Lemma~\ref{comparison lemma} on \([t_0/2,t_0]\) gives \(|v_n|\le B_n\). Since \(\theta(t_0)=1\), evaluation at \(t=t_0\) proves the estimate.
\end{proof}

\subsection{Analyticity of the normal derivative}\label{subsec_2_Appendix_0}

\begin{lemma}\label{Lem_analyticity_preservation}
    Let $f:(0,+\infty)\to C^\infty([0,1])$ be an analytic map. Denote by $L:C^\infty([0,1])\to \rr{}$ the operator
    \begin{align}
        L(f):=\pder{f}{s}(1).
    \end{align}
    Then, the function
    \begin{align}
        (0,+\infty)&\to C^\infty([0,1])\\ t&\mapsto L(f(t))
    \end{align}
    is analytic.
\end{lemma}
\begin{proof}
    Let's start by observing that the space $C^\infty([0,1])$ is a Fréchet space with respect to the family of seminorms
    \begin{align}
        \left\{f\mapsto \Theta_k(f):=\sup_{s\in [0,1]} |f^{(k)}(s)|\right\}_{k\geq 0}.
    \end{align}
    Moreover, we observe that the linear functional $L$ is continuous with respect to the Fréchet topology (i.e., is bounded with respect to a finite family of $\Theta_k$): indeed
    \begin{align}
        |L(f)|:=|f'(1)| \leq \Theta_1(f).
    \end{align}

    Now fix $t_0\in (0,+\infty)$: since $t\mapsto f(t)$ is analytic, there exist $\delta=\delta(t_0)>0$ and smooth functions $f_k\in C^\infty([0,1])$ such that
    \begin{align}
        f(t):=\sum_{k\geq 0} (t-t_0)^k f_k 
    \end{align}
    for every $|t-t_0|<\delta$, where the convergence has to be intended with respect to the topology of $C^\infty([0,1])$ as a Fréchet space. Since $L$ is linear and continuous (hence maps converging sequences into converging sequences), it follows that
    \begin{align}
        L(f(t)):=\sum_{k\geq 0} (t-t_0)^k L(f_k)
    \end{align}
    for every $|t-t_0|<\delta$. Since it holds for every $t_0\in (0,+\infty)$, the claim follows.
\end{proof}

%%%%%%%%%%%%%%%%%%%%%%%%%%%%%%%%%%%%%%%%%%%%%%%%%%%%%%%%%%%%%%%%%%%%%%%%%%%%%%%%%%%%%%%%%%
%%%%%%%%%%%%%%%%%%%%%%%%%%%%%%%%%%%%%%%%%%%%%%%%%%%%%%%%%%%%%%%%%%%%%%%%%%%%%%%%%%%%%%%%%%
%%%%%%%%%%%%%%%%%%%%%%%%%%%%%%%%%%%%%%%%%%%%%%%%%%%%%%%%%%%%%%%%%%%%%%%%%%%%%%%%%%%%%%%%%%
%%%%%%%%%%%%%%%%%%%%%%%%%%%%%%%%%%%%%%%%%%%%%%%%%%%%%%%%%%%%%%%%%%%%%%%%%%%%%%%%%%%%%%%%%%
%%%%%%%%%%%%%%%%%%%%%%%%%%%%%%%%%%%%%%%%%%%%%%%%%%%%%%%%%%%%%%%%%%%%%%%%%%%%%%%%%%%%%%%%%%
%%%%%%%%%%%%%%%%%%%%%%%%%%%%%%%%%%%%%%%%%%%%%%%%%%%%%%%%%%%%%%%%%%%%%%%%%%%%%%%%%%%%%%%%%%

\section{Proof of Lemma \ref{Lem_regularity temperature and flow}}\label{Sec_proof of: Lem_regularity temperature and flow}
We recall the definition of \textit{Bochner spaces} and some classical regularity results involving these spaces. We refer to \cite[Section 5.9.2]{Ev22}.

Let $(X,\norm{\cdot}{X})$ be a Banach space and fix $T>0$. Given any strongly measurable function (i.e., Bochner-measurable) $u:[0,T]\to X$ and $p\in [1,+\infty)$, we denote
\begin{align}
    \norm{u}{L^p(0,T;X)}:=\left(\int_0^T \norm{u(t)}{X}^p \dint t\right)^\frac{1}{p}
\end{align}
and
\begin{align}
    L^p(0,T;X):=\{u:[0,T]\to X\ :\ u \text{ is strongly measurable and } \norm{u}{L^p(0,T;X)}<+\infty\}.
\end{align}
Similarly, given a continuous function $u:[0,T]\to X$, we denote
\begin{align}
    \norm{u}{C([0,T];X)}:=\max_{0\leq t\leq T} \norm{u(t)}{X}
\end{align}
and
\begin{align}
    C([0,T];X):=\{u:[0,T]\to X\ :\ u \text{ is continuous and } \norm{u}{C([0,T];X)}<+\infty\}.
\end{align}

Given $u,v\in L^1(0,T;X)$, we say that $v$ is the \textit{weak derivative} of $u$, and we write $\partial_t u=v$, if
\begin{align}
    \int_0^T \psi'(t) u(t)\ \dint t=- \int_0^T \psi(t) v(t)\ \dint t \quad \quad \forall \psi \in C^\infty_c(0,T),
\end{align}
where the above integrals are intended in the Bochner sense. For any $p\in [1,+\infty)$, we denote
\begin{align}
    W^{1,p}(0,T;X):=\{u\in L^p(0,T;X)\ :\ \partial_t u \text{ exists in the weak sense and } \partial_t u\in L^p(0,T;X)\}
\end{align}
and
\begin{align}
    \norm{u}{W^{1,p}(0,T;X)}:=\norm{u}{L^p(0,T;X)}+\norm{\partial_t u}{L^p(0,T;X)}.
\end{align}
In the particular case $p=2$, we set
\begin{align}
    H^1(0,T;X):=W^{1,2}(0,T;X).
\end{align}
Lastly, we denote
\begin{align}
     W_T(X):=L^2(0,T;X)\cap H^1(0,T; X^*)
\end{align}
endowed with the norm $\norm{\cdot}{W_T(X)}:=\norm{\cdot}{L^2(0,T;X)}+ \norm{\partial_t \cdot }{L^2(0,T;X^*)}$, where $X^*$ is the topological dual space to $X$ endowed with the dual norm
\begin{align}
     \norm{f}{X^*}:=\sup \{\langle f,u\rangle \ :\ u\in X,\ \norm{u}{X}\leq 1\},
\end{align}
for $\langle\cdot,\cdot\rangle$ duality pairing.
\medskip

\begin{remark}
    Unless otherwise specified, all functional spaces in this section (e.g., Lebesgue and Sobolev spaces) are defined with respect to the Riemannian metric $g^0$.
\end{remark}

Using the notation introduced in Section \ref{sec:setting}, the energy space we are going to consider in the following is
\begin{align}
    W_T:=W_T(H_0^1(\Omega))=L^2(0,T;H_0^1(\Omega))\cap H^1(0,T; H^{-1}(\Omega))
\end{align}
endowed with the norm $\norm{\cdot}{W_T}:=\norm{\cdot}{L^2(0,T;H_0^1)}+ \norm{\partial_t \cdot }{L^2(0,T;H^{-1})}$, where
\begin{align}
    H^{-1}(\Omega):=\left(H_0^1(\Omega)\right)^*
\end{align}
and
\begin{align}
    \norm{f}{H^{-1}(\Omega)}:=\sup \{\langle f,u\rangle\ :\ u\in H^1_0(\Omega),\ \norm{u}{H_0^1(\Omega)}\leq 1\}.
\end{align}

\begin{theorem}[Theorems 2, 3 and 4 of Section 5.9.2 in \cite{Ev22}]\label{Thm_B1}\ 
    \begin{enumerate}
        \item For every $p\in [1,+\infty)$ we have
                \begin{align}
                W^{1,p}(0,T;X)\hookrightarrow C([0,T];X) \quad \text{continuously},
                \end{align}
                i.e., there exists a positive constant $C=C(T)$ such that
                \begin{align}
                    \norm{u}{C([0,T];X)}\leq C \norm{u}{W^{1,p}(0,T;X)}
                \end{align}
                for every $u\in W^{1,p}(0,T;X)$.

                \item We have
                \begin{align}
                    W_T\hookrightarrow C([0,T];L^2(\Omega)) \quad \text{continuously,}
                \end{align}
                i.e., there exists a positive constant $C=C(T)$ such that
                \begin{align}
                    \norm{u}{C([0,T];L^2)}\leq C \norm{u}{W_T}
                \end{align}
                for every $u\in W_T$.

                \item Let $m\in \mathbb{N}$, $m\geq 1$, and denote
                \begin{align}
                    W_T^m:=L^2(0,T;H^{m+2}(\Omega))\cap H^1(0,T; H^m(\Omega))
                \end{align}
                endowed with the norm $\norm{\cdot}{W_T^m}:=\norm{\cdot}{L^2(0,T;H^{m+2})}+\norm{\partial_t \cdot}{L^2(0,T;H^m)}$. Then, we have
                \begin{align}
                    W_T^m\hookrightarrow C([0,T];H^{m+1}(\Omega)) \quad \text{continuously},
                \end{align}
                i.e., there exists a positive constant $C=C(T,\Omega,m)$ such that
                \begin{align}
                    \norm{u}{C([0,T];H^{m+1})}\leq C \norm{u}{W_T^m}
                \end{align}
                for every $u\in W_T^m$.
    \end{enumerate}
\end{theorem}

On $Q=(0,1)\times\Omega$, define the spaces
\[
\begin{aligned}
    X&:=\{z\in C_t^{1,\alpha/2}C_x^{2,\alpha}(\overline Q):
           z=0\text{ on }\partial_{\rm p} Q\},\\
    Y&:=\{f\in C_t^{\alpha/2}C_x^{\alpha}(\overline Q):
           f=0\text{ on }\{0\}\times\Omega\},
\end{aligned}
\]
where $\partial_{\rm p} Q=(\{0\}\times \overline\Omega)\cup
([0,1]\times \partial\Omega)$. 
Next, we recall the following known properties of the Laplace--Beltrami operator.

\begin{lemma}\label{Lem_Properties A_phi}
    Let $\widetilde{\mathcal{U}}$ be the neighborhood of $0\in C^{2,\alpha}(\mathbb{S}^{N-1})$ defined in \eqref{U tilde}. For all $\phi\in \widetilde{\mathcal{U}}$, set $J_\phi=\frac{\dvol^{g^\phi}}{\dvol^{g^0}}$ (the Riemannian Jacobian) and $C_\phi=J_\phi (\dint\Psi^\phi)^{-1} (\Psi^\phi)^*$, where $(\Psi^\phi)^*:=((\dint \Psi^\phi)^{-1})^T$.
    Then, there exists a smaller neighborhood of $0\in C^{2,\alpha}(\mathbb{S}^{N-1})$, which we will call $\mathcal{U}\subset \widetilde{\mathcal{U}}$, such that the following operator $A_\phi\in \mathcal{L}(H_0^1(\Omega,g^0); H^{-1}(\Omega,g^0))$ is well-defined
    \begin{align}
        \langle A_\phi w, v\rangle =-\int_\Omega  g^0(C_{\phi}\nabla^{g^0} w, \nabla^{g^0} (J_\phi^{-1}v)) \dvol^{g^0} \quad \forall w,v \in H^1_0(\Omega).
    \end{align}
    Notice that $A_\phi$ which acts as the Laplace--Beltrami $\Delta^{g^\phi}$ when seen as a bounded linear operator from $(H_0^1(\Omega,g^\phi)$ to $H^{-1}(\Omega,g^\phi))$. Also, denote
    \begin{align}
        \mathcal{L}(H^1_0;H^{-1}):=\mathcal{L}(H_0^1(\Omega,g^0); H^{-1}(\Omega,g^0)).
    \end{align}
    
    Then, the following properties hold:
    \begin{enumerate}
        \item \label{prop A_phi anal L(H H^-1)} the map $\mathcal{U}\ni\phi\mapsto A_\phi$ is analytic with respect to the operator norm $\mathcal{L}(H_0^1; H^{-1})$;
        \item \label{prop A_phi anal L(X,Y)} with $A_\phi$ acting on the spatial
        variables, the map $\mathcal U\ni\phi\mapsto A_\phi\in\mathcal L(X,Y)$
        is real analytic in the operator norm;
        \item \label{prop A_phi bound} there exists a positive constant $C>0$ such that
        \begin{align}
            \norm{A_\phi-\Delta^{g^0}}{\mathcal{L}(H_0^1;H^{-1})}\leq C \norm{\phi}{C^{2,\alpha}(\sss^{N-1})} \quad \forall \phi\in \mathcal{U};
        \end{align}
        \item \label{prop A_phi coercive} for every $\phi\in\mathcal U$, the operator $A_\phi$ is uniformly
        elliptic and $-A_\phi$ is coercive on $H_0^1(\Omega)$.
    \end{enumerate}
\end{lemma}
\begin{proof}
   Recall that both matrix inversion and multiplication in H\"older Banach algebras are analytic maps. Indeed, by the H\"older product estimate \cite[(4.7), section 4.1]{Gt77} and the Leibniz rule, multiplication in $C^{1,\alpha}(\overline \Omega; \mathbb{R}^{N\times N})$ is continuous bilinear and hence real analytic. Moreover, inversion is real analytic on the open set of invertible elements of $C^{1,\alpha}(\overline \Omega; \mathbb{R}^{N\times N})$ (see \cite[Propositions 3.4–3.5]{Gloeckner2002}).
    As a result,  $J_\phi^{-1}$ and (up to shrinking $\widetilde{\mathcal{U}}$ to have a small enough perturbation of the identity) $C_\phi$ depend analytically on $\phi$ in $C^{1,\alpha}(\overline{\Omega})$ and its matrix-valued counterpart. Hence, the map $\phi\mapsto A_\phi$ is analytic in the operator norm $\mathcal{L}(H^1_0;H^{-1})$, $A_0=\Delta^{g^0}$ and
    \begin{align}
        \norm{A_\phi-\Delta^{g^0}}{\mathcal{L}(H^1_0;H^{-1})}\leq C \norm{\phi}{C^{2,\alpha}(\sss^{N-1})}.
    \end{align}
    This proves $(\ref{prop A_phi anal L(H H^-1)})$. 

To prove $(\ref{prop A_phi anal L(X,Y)})$, notice that $A_\phi$ can be written as
\[
    A_\phi z=\sum_{i,j=1}^N a_\phi^{ij}\partial_{ij}z
                 +\sum_{j=1}^N b_\phi^j\partial_j z,
\]
where the coefficients $a_{\phi}^{i,j}$ and $b_\phi^{j}\in C^{\alpha}(\overline\Omega)$ depend analytically on $\phi$. 
For an arbitrary pair of such coefficient
fields $(a,b)$, set $M(a,b)z=a:D_x^2z+b\cdot\nabla_x z$.
For $z\in X$, both $D_x^2z$ and $\nabla_x z$ belong to
$C_t^{\alpha/2}C_x^{\alpha}(\overline Q)$ and vanish at $t=0$ since
$z(0,\cdot)\equiv0$. Thus $M(a,b)z$ satisfies the corner condition in $Y$.
Constant extension in time then maps $C^{\alpha}(\overline\Omega)$
continuously into $C_t^{\alpha/2}C_x^\alpha(\overline Q)$. The product estimate
$[fg]_{\alpha/2,\alpha}\leq\|f\|_\infty[g]_{\alpha/2,\alpha}
+\|g\|_\infty[f]_{\alpha/2,\alpha}$ on $\overline Q$ gives
\[
    \|M(a,b)z\|_Y
    \leq C\bigl(\|a\|_{C^{\alpha}(\overline\Omega)}
               +\|b\|_{C^{\alpha}(\overline\Omega)}\bigr)\|z\|_X .
\]
Hence $(a,b)\mapsto M(a,b)$ is bounded and linear into $\mathcal L(X,Y)$,
and $\phi\mapsto M(a_\phi,b_\phi)=A_\phi$ is real analytic in the operator
norm, as claimed.
    As $A_0=\Delta^{g^0}$, the mean value inequality gives $(\ref{prop A_phi bound})$ on a smaller ball about $0$.
Finally, to prove $(\ref{prop A_phi bound})$, after shrinking $\widetilde{\mathcal{U}}$ we get $\mathcal{U}\subseteq\widetilde{\mathcal{U}}$ such that for any $\phi \in \mathcal{U}$
    \begin{align}
        -\langle A_\phi v,v \rangle \geq \frac{1}{2} \norm{\nabla^{g^0}v}{L^2(\Omega,g^0)}^2 \quad \forall v \in H_0^1(\Omega,g^0).
    \end{align}
\end{proof}

\begin{proof}[Proof of Lemma~\ref{Lem_regularity temperature and flow}]
Identify $\Omega$ with $B$ via $\Upsilon$ and use Cartesian coordinates.
Since $\chi$ vanishes near the origin, $\phi\mapsto\Psi^\phi$ is affine
and continuous into $C^{2,\alpha}(\overline B;\mathbb R^N)$. Thus,
\begin{equation*}
J_\phi=\det D\Psi^\phi, \quad  J_\phi^{-1},\quad \text{and }\quad G_\phi=(g^\phi)^{-1}=[(D\Psi^\phi)^T D\Psi^\phi]^{-1} 
\end{equation*}
depend analytically on $\phi$ in $C^{1,\alpha}$ near $0$, by the
Banach algebra property and the Neumann series. In particular,
\[
    A_\phi v:=\Delta^{g^\phi}v
    =J_\phi^{-1}\operatorname{div}(J_\phi G_\phi\nabla v)
\]
has coefficients depending analytically on $\phi$ in $C^{0,\alpha}$.
The same formula gives analyticity in $\mathcal L(H_0^1,H^{-1})$, since
$C^{1,\alpha}$ functions act by multiplication on $H_0^1$ and, by duality,
on $H^{-1}$. Recall that $A_0=\Delta$ and that we can choose an open neighborhood
$\mathcal U\subset\widetilde{\mathcal U}$ of $0$ on which $A_\phi$ is
uniformly elliptic and $-A_\phi$ is coercive by Lemma~\ref{Lem_Properties A_phi}.

For $T>0$ let $W_T:=L^2(0,T;H_0^1)\cap H^1(0,T;H^{-1})$
Recall that, by \cite[Section 5.9.2, Theorem 3]{Ev22},
we have the continuous embedding
\begin{equation}\label{continuous embedding}
W_T\hookrightarrow C([0,T];L^2(\Omega)).
\end{equation}

The operator
\[
    \mathcal B_\phi\colon W_T\longrightarrow
    L^2(0,T;H^{-1})\times L^2,\qquad
    v\longmapsto(\partial_t v-A_\phi v,v(0))
\]
depends analytically on $\phi$ and is an isomorphism by
\cite[Ch.~III, Theorem~4.1 and Remark~4.3]{LM12}. By analyticity of
inversion, $u_\phi=\mathcal B_\phi^{-1}(0,\mathbf 1)$ depends analytically
on $\phi$ in $W_T$. Since the initial trace operator $v\mapsto v(0)$ is linear and continuous from $W_T$ to $L^2(\Omega)$ (by the continuous embedding \eqref{continuous embedding}), one can interchange the order of trace and differentiation to obtain
\begin{equation}\label{Eq_dot(U)=0}
    \dot U(0)=\left.\frac{d}{d\varepsilon}\right|_{\varepsilon=0}
    u_{\varepsilon w}(0)=0 \qquad\text{in }L^2(\Omega), \quad \forall w\in C^{2,\alpha}(\mathbb S^{N-1}).
\end{equation}

To overcome the incompatibility of the initial and boundary data, we
integrate twice in time. The function $V_\phi(t)=\int_0^t(t-\tau)u_\phi(\tau)\,d\tau$
has zero initial and lateral traces, and integration by parts in $H^{-1}$ gives
\[
    (\partial_t-A_\phi)V_\phi(t)
    =\int_0^t u_\phi(\tau)\,d\tau-\int_0^t(t-\tau)\partial_\tau u_\phi(\tau)\,d\tau
    =t\mathbf 1.
\]
The forcing term $t\mathbf 1$ now vanishes at $t=0$. To treat time as a parameter, set
\begin{equation*}
z_{\phi,\rho}(\tau):=V_\phi(\rho\tau)\quad \text{for } \rho>0,\; 0\leq\tau\leq1.    
\end{equation*}
Define
\[
    \mathcal R\colon\mathcal U\times(0,\infty)\times X\longrightarrow Y,
    \qquad
    \mathcal R(\phi,\rho,z)=\partial_t z-\rho A_\phi z-\rho^2 t\mathbf 1.
\]
The map $\mathcal{R}$ is well defined and analytic by item $(\ref{prop A_phi anal L(X,Y)})$ of Lemma~\ref{Lem_Properties A_phi}. Since $Y$ encodes
exactly the compatibility condition for zero parabolic data, the Dirichlet
Schauder theorem \cite[Theorem~5.14]{Li96} implies that
$D_z\mathcal R=\partial_t-\rho A_\phi\colon X\to Y$ is an isomorphism
for every $(\phi,\rho)$. The change of variables $t\mapsto \rho t$ in the definition of $z_{\phi,\rho}$ gives
\begin{equation*}
(\partial_t-\rho A_\phi)z_{\phi,\rho}=\rho^2 t\mathbf 1
\end{equation*}
weakly. Since $X\subset W_1$, uniqueness of weak solutions identifies
the zero of $\mathcal R(\phi,\rho,\cdot)$ in $X$ with $z_{\phi,\rho}$.
The analytic implicit function theorem \cite[Theorem~4.5.4]{BT03} now
gives joint analyticity of $(\phi,\rho)\mapsto z_{\phi,\rho}$ in $X$.

Evaluation at $t=1$ is bounded from $X$ to $C^{2,\alpha}(\overline\Omega)$.
Thus the map
\begin{equation*}
(\phi,\rho)\mapsto z_{\phi,\rho}(1)=V_\phi(\rho)\in C^{2,\alpha}(\overline\Omega)
\end{equation*}
 and (in particular) its second
derivative in $\rho$ are analytic in this same space. Under the continuous
inclusion into $L^2(\Omega)$ we obtain, by continuity of $u_\phi$ in $L^2$,
\[
    \left.\partial_\rho^2 z_{\phi,\rho}(1)\right|_{\rho=t}
    =\frac{d^2}{dt^2}\int_0^t(t-\tau)u_\phi(\tau)\,d\tau=u_\phi(t)
    \qquad(t>0).
\]
This proves the assertion for the temperature. On $\partial\Omega$, with $n(x)=x$,
\[
    \nu_\phi=\frac{G_\phi n}{\sqrt{n\cdot G_\phi n}},
    \qquad H^t(\phi)=\nabla u_\phi(t)|_{\partial\Omega}\cdot\nu_\phi .
\]
The normal depends analytically on $\phi$ in $C^{1,\alpha}$, so the trace
and product estimates give the assertion for $H^t(\phi)$.

It remains to prove the smoothness assertions for the maps 
 \begin{align}
        \phi\mapsto u_\phi \in C^q\big([T_1,T_2]; C^{2,\alpha}(\overline{\Omega})\big) \quad \text{and}\quad \phi\mapsto H^\bullet (\phi) \in C^q\big([T_1,T_2]; C^{1,\alpha}(\sss^{N-1})\big).
    \end{align}
 To this end, fix $q\geq 0$
and $0<\tau<T<+\infty$, set $I=[T_1,T_2]$ and take an integer $m>q$.
Let $F(\phi,t)$ denote either $u_\phi(t)$ or $H^t(\phi)$, and let $E$ be its target
space. Also, for the sake of brevity, set
\[
    P=C^{2,\alpha}(\mathbb{S}^{N-1}).
\]
Consider the map
\[
    F\colon\mathcal{U}\times(0,+\infty)\to E,\qquad
    (\phi,t)\mapsto\big(u_\phi(t,\cdot),H^t(\phi)\big),
\]
which is real analytic by the first part of the proof.

For every integer $k\geq 0$, set
$\mathcal{E}_k=\mathcal{L}^k(P;C^m(I;E))$, with the convention that
$\mathcal{E}_0=C^m(I;E)$, and define
$\mathcal{F}_k\colon\mathcal{U}\to\mathcal{E}_k$ by
\[
    \big(\mathcal{F}_k(\phi)[h_1,\ldots,h_k]\big)(t)
    :=D_\phi^kF(\phi,t)[h_1,\ldots,h_k].
\]
Observe that each $\mathcal{F}_k$ is well-defined and continuous.
Indeed, endowing $C^m(I;E)$ with the maximum norm, we have
\begin{align*}
    \|\mathcal{F}_k(\phi+h)-\mathcal{F}_k(\phi)\|_{\mathcal{E}_k}
    =
    \max_{0\leq j\leq m}\sup_{t\in I}
    \big\|
    \partial_t^jD_\phi^kF(\phi+h,t)
    -\partial_t^jD_\phi^kF(\phi,t)
    \big\|_{\mathcal{L}^k(P;E)}
    \longrightarrow 0
\end{align*}
as $h\to 0$ in $P$, by the joint continuity of the mixed derivatives
of $F$ and the compactness of $I$. Indeed, if this were not the case, for some
$0\leq j\leq m$, there would exist $\varepsilon>0$ and sequences
$h_n\to 0$ in $P$ and $t_n\in I$ such that
\[
    \big\|
    \partial_t^jD_\phi^kF(\phi+h_n,t_n)
    -\partial_t^jD_\phi^kF(\phi,t_n)
    \big\|_{\mathcal{L}^k(P;E)}
    \geq\varepsilon.
\]
Up to extracting a subsequence, we may assume that $t_n\to t_*\in I$. Taking the limit as $n\to infty$ in the inequality above then contradicts the continuity of $\partial_t^jD_\phi^kF$
at $(\phi,t_*)$.

Now, for every $h\in P$ sufficiently small, applying the fundamental
theorem of calculus to the map
\[
    [0,1]\ni s\mapsto
    \partial_t^jD_\phi^kF(\phi+sh,t)
\]
and taking the supremum over $t\in I$ and $0\leq j\leq m$, we obtain
\begin{align*}
    &\big\|
    \mathcal{F}_k(\phi+h)-\mathcal{F}_k(\phi)
    -\mathcal{F}_{k+1}(\phi)[h,\cdot]
    \big\|_{\mathcal{E}_k}\\
    &\qquad\leq
    \|h\|_P\sup_{s\in[0,1]}
    \big\|
    \mathcal{F}_{k+1}(\phi+sh)-\mathcal{F}_{k+1}(\phi)
    \big\|_{\mathcal{E}_{k+1}}
    =o(\|h\|_P),
\end{align*}
where the last equality follows from the continuity of
$\mathcal{F}_{k+1}$ proved above. Hence,
\[
    D\mathcal{F}_k(\phi)[h]
    =\mathcal{F}_{k+1}(\phi)[h,\cdot]
    \qquad\text{for every }k\geq 0.
\]
It follows inductively that
\[
    \mathcal{U}\ni\phi\mapsto
    \mathcal{F}_0(\phi)=F(\phi,\cdot)\in C^m(I;E)
\]
is smooth. The desired conclusion follows from the continuous
embedding $C^m(I;E)\hookrightarrow C^q(I;E)$.
\end{proof}

%%%%%%%%%%%%%%%%%%%%%%%%%%%%%%%%%%%%%%%%%%%%%%%%%%%%%%%%%%%%%%%%%%%%%%%%%%%%%%%%%%%%%%%%%%
%%%%%%%%%%%%%%%%%%%%%%%%%%%%%%%%%%%%%%%%%%%%%%%%%%%%%%%%%%%%%%%%%%%%%%%%%%%%%%%%%%%%%%%%%%
%%%%%%%%%%%%%%%%%%%%%%%%%%%%%%%%%%%%%%%%%%%%%%%%%%%%%%%%%%%%%%%%%%%%%%%%%%%%%%%%%%%%%%%%%%
%%%%%%%%%%%%%%%%%%%%%%%%%%%%%%%%%%%%%%%%%%%%%%%%%%%%%%%%%%%%%%%%%%%%%%%%%%%%%%%%%%%%%%%%%%
%%%%%%%%%%%%%%%%%%%%%%%%%%%%%%%%%%%%%%%%%%%%%%%%%%%%%%%%%%%%%%%%%%%%%%%%%%%%%%%%%%%%%%%%%%
%%%%%%%%%%%%%%%%%%%%%%%%%%%%%%%%%%%%%%%%%%%%%%%%%%%%%%%%%%%%%%%%%%%%%%%%%%%%%%%%%%%%%%%%%%

\section{Elliptic regularity}\label{sec_Appendix_1}
Let fix $w:\partial \Omega\to \rr{}$ smooth enough and denote by $\mathfrak{H}[w]$ the harmonic extension of $w$ into $\Omega$. The \textit{elliptic Dirichlet-to-Neumann operator} is defined as
\begin{align}
    \Lambda:w\mapsto\pder{\mathfrak{H}[w]}{\nu}.
\end{align}
We recall the following classical results.

\begin{lemma}\label{lem_1_regularity_II} Fix $p>1$ and $\alpha \in (0,1)$.
    \begin{enumerate}
        \item If $w\in W^{1,p}(\partial \Omega)$, then $\mathfrak{H}[w]\in W^{1,p}(\Omega)$ and $\norm{\mathfrak{H}[w]}{W^{1,p}(\Omega)}\leq C \norm{w}{W^{1,p}(\partial \Omega)}$.
        \item If $w\in C^{0,\alpha}(\partial \Omega)$, then $\mathfrak{H}[w]\in C^{0,\alpha}(\overline{\Omega})$ and $\norm{\mathfrak{H}[w]}{C^{0,\alpha}(\overline{\Omega})}\leq C \norm{w}{C^{0,\alpha}(\partial \Omega)}$.
        \item If $w\in C^{1,\alpha}(\partial \Omega)$, then $\mathfrak{H}[w]\in C^{1,\alpha}(\overline{\Omega})$ and $\norm{\mathfrak{H}[w]}{C^{1,\alpha}(\overline{\Omega})}\leq C \norm{w}{C^{1,\alpha}(\partial \Omega)}$.
    \end{enumerate}
\end{lemma}
\begin{proof}
    \begin{enumerate}
        \item Theorem 7.10.2 in \cite{Me18}.

        \item Theorem 8.29 in \cite{Gt77}.

        \item Theorem 6.11.3 in \cite{Me18}.
    \end{enumerate}
\end{proof}

Let us observe that
\begin{align}
        \mathbb{L}^t[w]=\mathbb{A}_1^t[w]+q(t)w
\end{align}
where $q(t)=\pder{^2 u_0}{s^2}(t,1)$, $\mathbb{A}_1^t[w]=\pder{v_w}{\nu}(t,\cdot)$ and $v_w(t,s,\xi)=\dot{U}(t,s)-\chi(s) w(\xi) \pder{u_0}{s}(t,s,\xi)$ is the solution to
\begin{align}
        \begin{cases}\label{Eq_ellipticiti_app0_II}
            \left(\pder{}{t}-\Delta^{g^0}\right) v_w=0 & \inn (0,+\infty)\times \Omega\\
            v_w=-Ww & \onn \{0\}\times \Omega\\
            v_w=a(t)w(\xi) & \onn (0,+\infty)\times \partial \Omega,
        \end{cases}
\end{align}
where the initial condition is intended to be in the following trace sense:
\begin{equation*}
    \norm{v_w(t,\cdot)+W(t,\cdot) w}{L^2(\Omega)}\to 0\quad \text{as }t\to 0.
\end{equation*}
In particular, the operator $w\mapsto q(t)w$ is of order zero. We focus on the operator $\mathbb{A}_1^t$.

Next, choosing a cut-off function $\zeta\in C^\infty_c((0,+\infty))$ so that $\zeta(t)\equiv 1$ in a neighborhood of $t_0$ and defining
\begin{align}
    a_0(t):=\zeta(t)a(t) \quad \textnormal{and} \quad a_1(t):=(1-\zeta(t))a(t),
\end{align}
we have that $a_0(t_0)=a(t_0)$ and
\begin{align}
    \mathbb{A}_1^{t_0}[w]=\pder{v_0}{\nu}(t_0,\cdot)+\pder{v_1}{\nu}(t_0,\cdot)
\end{align}
where $v_i$ is the solution to the Dirichlet heat problem \eqref{Eq_ellipticiti_app0_II} with boundary data $a_i(t)w(\xi)$. 

Denoting by $k$ the Dirichlet heat kernel of $(\Omega,g^0)$, by the Duhamel principle/representation formula we have
\begin{align}
    v_1 (t_0,x)=-\int_0^{t_0} \int_{\partial \Omega} \pder{k}{\nu_y}(t_0-s,x,y)a_1(s)w(y)\ \dint s \ \dint\sigma_y
\end{align}
and hence
\begin{align}
    \pder{v_1}{\nu_x} (t_0,x)=-\int_0^{t_0} \int_{\partial \Omega} \pder{}{\nu_x}\pder{k}{\nu_y}(t_0    -s,x,y)a_1(s)w(y)\ \dint s \ \dint\sigma_y.
\end{align}
Since $\zeta\equiv 1$ in a neighborhood of $t_0$, there exists $\delta>0$ so that $\zeta|_{[t_0-\delta,t_0+\delta]}\equiv 1$, and hence
\begin{align}
    \pder{v_1}{\nu_x} (t_0,x)=-\int_0^{t_0-\delta} \int_{\partial \Omega} \pder{}{\nu_x}\pder{k}{\nu_y}(t_0    -s,x,y)a_1(s)w(y)\ \dint s \ \dint\sigma_y.
\end{align}
In particular
\begin{align}
    0<s<t_0-\delta \quad \Rightarrow \quad 0<\delta<t_0-s.
\end{align}
Define
\begin{align}
    R_{t_0}(x,y)
    &:=
    -\int_0^{t_0-\delta}
   \pder{}{\nu_x}\pder{k}{\nu_y}(t_0    -s,x,y) a_1(s) \text{d}s .
\end{align}
Since $t_0-s\ge\delta>0$ on the domain of integration, the heat kernel is smooth there, together with all its derivatives in
$x$ and $y$. Hence
\begin{align}
    R_{t_0}\in C^\infty(\partial\Omega\times\partial\Omega).
\end{align}
Moreover,
\begin{align}
    \mathbb{A}_{1,1}^{t_0}[w](x)=\int_{\partial\Omega}R_{t_0}(x,y)w(y)\ \text{d}\sigma_y .
\end{align}
Thus $A_{1,1}^{t_0}$ is an integral operator with smooth kernel and
therefore is smoothing. As a consequence, the regularity properties of $\mathbb{A}_1^{t_0}$ are completely determined by that of
\begin{align}
    \mathbb{A}_{1,0}^{t_0}:w\mapsto \pder{v_0}{\nu} (t_0,x).
\end{align}
Defining $z_w:=v_0-a_0 \mathfrak{H}[w]$ we have that
\begin{align}
    \begin{cases}
        (\pder{}{t}-\Delta^{g^0})z_w=-a_0' \mathfrak{H}[w] & \inn (0,+\infty)\times \Omega\\ z_w=0 & \onn \{0\}\times \Omega\\ z_w=0 & \onn (0,+\infty)\times \partial \Omega.
    \end{cases}
\end{align}
Hence
\begin{align}
    \mathbb{A}_{1,0}^{t_0}[w]=\pder{v_0}{\nu}(t_0,\cdot)=a_0(t_0) \Lambda[w]+\pder{z_w}{\nu}(t_0,\cdot).
\end{align}
We set
\begin{align}
    S_{t_0}:w\mapsto \pder{z_w}{\nu}(t_0,\cdot)
\end{align}
so to have
\begin{align}
    \mathbb{A}_1^{t_0}&=a(t_0)\Lambda+S_{t_0}+\mathbb{A}_{1,1}^{t_0}
\end{align}

The following regularity result holds.

\begin{lemma}\label{lem_2_regularity_II} Fix $t_0>0$, $p>1$ and $\alpha \in (0,1)$.
    \begin{enumerate}
        \item If $w\in W^{1,p}(\partial \Omega)$, then $z_w(t_0,\cdot)\in W^{3,p}(\Omega)$ and $\norm{z_w(t_0,\cdot)}{W^{3,p}(\Omega)}\leq C \norm{w}{W^{1,p}(\partial \Omega)}$.
        \item If $w\in C^{0,\alpha}(\partial \Omega)$, then $z_w(t_0,\cdot)\in C^{2,\alpha}(\overline{\Omega})$ and $\norm{z_w(t_0,\cdot)}{C^{2,\alpha}(\overline{\Omega})}\leq C \norm{w}{C^{0,\alpha}(\partial \Omega)}$.
        \item If $w\in C^{1,\alpha}(\partial \Omega)$, then $z_w(t_0,\cdot)\in C^{3,\alpha}(\overline{\Omega})$ and $\norm{z_w(t_0,\cdot)}{C^{3,\alpha}(\overline{\Omega})}\leq C \norm{w}{C^{1,\alpha}(\partial \Omega)}$.
    \end{enumerate}
\end{lemma}
\begin{proof}
    By the Duhamel principle, setting $W:=\mathfrak{H}[w]$ and $z=z_w$,
    \begin{align}
        z(t_0,\cdot)=-\int_0^{t_0} a_0'(t_0-\tau)\mathcal{P}_\tau [W]\ \dint \tau
    \end{align}
    where $\mathcal{P}_\tau$ denotes the Dirichlet heat semigroup associated to $\Omega$. Hence
    \begin{align}
        \Delta z(t_0,\cdot)&=-\int_0^{t_0}a_0'(t_0-\tau) \Delta \mathcal{P}_\tau[W]\ \dint \tau\\
        &=-\int_0^{t_0}a_0'(t_0-\tau) \pder{}{\tau} \mathcal{P}_\tau[W]\ \dint \tau\\
        &=a_0'(t_0)W - a_0'(0) \mathcal{P}_{t_0}[W]-\int_0^{t_0} a''_0(t_0-\tau)\mathcal{P}_\tau[W]\ \dint \tau\\
        &=a_0'(t_0)W -\int_0^{t_0} a''_0(t_0-\tau)\mathcal{P}_\tau[W]\ \dint \tau.
    \end{align}
    Moreover
    \begin{align}\label{App_0_Lem_2}
        \nabla \Delta z(t_0,\cdot)=a_0'(t_0)\nabla W -\int_0^{t_0} a''_0(t_0-\tau) \nabla \mathcal{P}_\tau[W]\ \dint \tau.
    \end{align}
Hence:
\begin{enumerate}
   \item {Let $1<p<\infty$. Since Dirichlet heat semigroup is a bounded analytic
semigroup on $L^p(\Omega)$, for every $f\in L^p(\Omega)$ 
and $0<\tau\le t_0$ we have \cite[Theorem 6.13(c), p.~74]{Pa83}
\begin{align*}
    \norm{\mathcal{P}_\tau f}{L^p(\Omega)}
    &\le C\norm{f}{L^p(\Omega)},\\
    \norm{\Delta\mathcal{P}_\tau f}{L^p(\Omega)}
    &\le C\tau^{-1}\norm{f}{L^p(\Omega)}.
\end{align*}
Since $\mathcal{P}_\tau f\in W^{2,p}(\Omega)
\cap W^{1,p}_0(\Omega)$,
the global elliptic estimate \cite[Theorem 9.13]{Gt77} yields
\begin{align*}
    \norm{\mathcal{P}_\tau f}{W^{2,p}(\Omega)}
    &\le C\left(
        \norm{\mathcal{P}_\tau f}{L^p(\Omega)}
        +\norm{\Delta\mathcal{P}_\tau f}{L^p(\Omega)}
        \right)\\
    &\le C_{t_0}\tau^{-1}\norm{f}{L^p(\Omega)}.
\end{align*}
Finally, the Gagliardo--Nirenberg interpolation
inequality
\cite[Section 9.8, p.~313, Example 1(b)]{Brezis2011}
\begin{align*}
    \norm{\nabla v}{L^p(\Omega)}
    \le C\norm{v}{L^p(\Omega)}^{1/2}
          \norm{v}{W^{2,p}(\Omega)}^{1/2},
\end{align*}
gives
\begin{align*}
    \norm{\nabla\mathcal{P}_\tau f}{L^p(\Omega)}
    \le C_{t_0}\tau^{-1/2}\norm{f}{L^p(\Omega)}.
\end{align*}
Consequently, by \eqref{App_0_Lem_2} and the smoothness
of $a_0$ we have
\begin{align*}
    \norm{\nabla\Delta z(t_0,\cdot)}{L^p(\Omega)}
    &\le |a_0'(t_0)|\norm{\nabla W}{L^p(\Omega)}
    +C\norm{W}{L^p(\Omega)}
      \int_0^{t_0}|a_0''(t_0-\tau)|
      \tau^{-1/2}\,\dint\tau\\
    &\le C_{t_0}\norm{W}{W^{1,p}(\Omega)}.
\end{align*}
We explicitely note that the integral is finite because $\tau^{-1/2}$
is integrable at the origin. The preceding
representation of $\Delta z$ also gives
\begin{align*}
    \norm{\Delta z(t_0,\cdot)}{L^p(\Omega)}
    \le C_{t_0}\norm{W}{L^p(\Omega)}.
\end{align*}}
    By setting $u:=z(t_0,\cdot)$ and $h=-\Delta z(t_0,\cdot)$, we have
    \begin{align}
        \begin{cases}
            -\Delta u=h & \inn \Omega \\ u=0 & \onn \partial \Omega
        \end{cases}
    \end{align}
    so by \cite[Theorem 9.2.3]{Kr08} we have
    \begin{align}
        \norm{z(t_0,\cdot)}{W^{3,p}(\Omega)}& \leq C\norm{\Delta z(t_0,\cdot)}{W^{1,p}(\Omega)}\\
        &\leq C\left(\norm{\Delta z(t_0,\cdot)}{L^p(\Omega)}+\norm{\nabla \Delta z(t_0,\cdot)}{L^p(\Omega)}\right)\\
        &\leq \widehat{C}_0 \norm{W}{W^{1,p}(\Omega)}\\
        &= \widehat{C}_0 \norm{\mathfrak{H}[w]}{W^{1,p}(\Omega)}\\
        &\leq \widehat{C}_1 \norm{w}{W^{1,p}(\partial \Omega)},
    \end{align}
    where the last inequality follows from Lemma \ref{lem_1_regularity_II}.

    \item By \cite[Theorem 4.28, page 77]{Li96}
    \begin{align}
        \norm{z(t_0,\cdot)}{C^{2,\alpha}(\overline{\Omega})}&\leq C\norm{\mathfrak{H}[w]}{C^{0,\alpha}(\overline{\Omega})}\\
        &\leq C\norm{w}{C^{0,\alpha}(\partial \Omega)},
    \end{align}
    where the last inequality follows from Lemma \ref{lem_1_regularity_II}.
    
    \item By \eqref{App_0_Lem_2}
    \begin{align}
        \norm{\nabla \Delta z(t_0,\cdot)}{C^{0,\alpha}(\overline{\Omega})}&\leq C \norm{\nabla W}{C^{0,\alpha}(\overline{\Omega})}+C \int_0^{t_0} |a''_0|(t_0-\tau) \norm{\nabla \mathcal{P}_\tau[W]}{C^{0,\alpha}(\overline{\Omega})}\ \dint \tau\\
        &\leq \textnormal{\cite[Theorem 5.3.1, page 72]{Am95}}\\
        &\leq C\norm{\nabla W}{C^{0,\alpha}(\overline{\Omega})}+C \int_0^{t_0} |a''_0|(t_0-\tau) \widetilde{C}\tau^{-\frac{1+\alpha}{2}} \norm{W}{C^0(\overline{\Omega})}\ \dint \tau\\
        &\leq \widehat{C}\norm{W}{C^{1,\alpha}(\overline{\Omega})}.
    \end{align}
    By standard Schauder estimates, see \cite[Theorem 6.19/6.15]{Gt77},
    \begin{align}
        \norm{z(t_0,\cdot)}{C^{3,\alpha}(\overline{\Omega})}& \leq C\norm{\Delta z(t_0,\cdot)}{C^{1,\alpha}(\overline{\Omega})}\\
        &\leq C\left(\norm{\Delta z(t_0,\cdot)}{C^{0}(\overline{\Omega})}+\norm{\nabla \Delta z(t_0,\cdot)}{C^{0,\alpha}(\overline{\Omega})}\right)\\
        &\leq \widehat{C}_0 \norm{W}{C^{1,\alpha}(\overline{\Omega})}\\
        &= \widehat{C}_0 \norm{\mathfrak{H}[w]}{C^{1,\alpha}(\overline{\Omega})}\\
        &\leq \widehat{C}_1 \norm{w}{C^{1,\alpha}(\partial \Omega)},
    \end{align}
    where the last inequality follows from Lemma \ref{lem_1_regularity_II}.
\end{enumerate}
\end{proof}

As a direct consequence

\begin{corollary}\label{cor_3_regularity_II} Fix $t_0>0$, $p>1$ and $\alpha \in (0,1)$. The following linear maps are bounded (i.e., continuous)
\begin{enumerate}
    \item $S_{t_0}:W^{1,p}(\partial \Omega)\to W^{1,p}(\partial \Omega)$;
    \item $S_{t_0}:C^{0,\alpha}(\partial \Omega)\to C^{0,\alpha}(\partial \Omega)$;
    \item $S_{t_0}:C^{1,\alpha}(\partial \Omega)\to C^{1,\alpha}(\partial \Omega)$.
\end{enumerate}    
\end{corollary}
\begin{proof}
    We have, using \cite[Theorem 1.5.1.2, page 37]{Gr85} and Lemma \ref{lem_2_regularity_II},
    \begin{align}
        \norm{S_{t_0}[w]}{W^{1,p}(\partial \Omega)}&=\norm{\pder{z_w}{\nu}(t_0,\cdot)}{W^{1,p}(\partial \Omega)}\\
        &\leq C \norm{z_w}{W^{3,p}(\Omega)}\\
        &\leq \norm{w}{W^{1,p}(\partial \Omega)}.
    \end{align}
    Similarly, by Lemma \ref{lem_2_regularity_II},
    \begin{align}
        \norm{S_{t_0}[w]}{C^{0,\alpha}(\partial \Omega)}&=\norm{\pder{z_w}{\nu}(t_0,\cdot)}{C^{0,\alpha}(\partial \Omega)}\\
        &\leq C \norm{z_w}{C^{2,\alpha}(\overline{\Omega})}\\
        &\leq \norm{w}{C^{0,\alpha}(\partial \Omega)}
    \end{align}
    and
    \begin{align}
        \norm{S_{t_0}[w]}{C^{1,\alpha}(\partial \Omega)}&=\norm{\pder{z_w}{\nu}(t_0,\cdot)}{C^{1,\alpha}(\partial \Omega)}\\
        &\leq C \norm{z_w}{C^{3,\alpha}(\overline{\Omega})}\\
        &\leq \norm{w}{C^{1,\alpha}(\partial \Omega)}.
    \end{align}
\end{proof}

We now establish the following result

\begin{proposition}\label{prop_regularity_II}
    In the notation of Section \ref{sec_bifurcation}, let $f\in S_1$ so that $P_{2m}f=0$. Denote $\mathcal{T}:=\left(\mathbb{L}^{t_1}-\gamma_{2m}\mathbb{L}^{t_2}\right)$ and consider $w_f\in W^{2m}_2$ so that $P[\mathcal{T}[w_f]]=f$. Then, $w_f\in S_2$.
\end{proposition}
\begin{proof}
    Let us observe that
    \begin{align}
        \mathcal{T}=c_{\gamma_{2m}}\Lambda + K_{\gamma_{2m}}
    \end{align}
    where
    \begin{align}
        c_{\gamma_{2m}}=a(t_1)-\gamma_{2m} a(t_2)
    \end{align}
    and
    \begin{align}
        K_{\gamma_{2m}}=(S_{t_1}-\gamma_{2m}S_{t_2})+(\mathbb{A}^{t_1}_{1,1}-\gamma_{2m}\mathbb{A}^{t_2}_{1,1})+(q(t_1)-\gamma_{2m}q(t_2))Id.
    \end{align}
    By Corollary \ref{cor_3_regularity_II}
    \begin{align}\label{app_0_prop_regularity_II}
        K_{\gamma_{2m}}: W^{1,p}(\partial \Omega)&\to W^{1,p}(\partial \Omega)\\
        C^{0,\alpha}(\partial \Omega)&\to C^{0,\alpha}(\partial \Omega)\\
        C^{1,\alpha}(\partial \Omega)&\to C^{1,\alpha}(\partial \Omega).
    \end{align}
    We observe that, since every $w_{2j}$ has zero integral, then (by density) $w_f$ has zero integral. Moreover, by the divergence theorem (recall: $\Lambda[w_f]=\partial_\nu \mathfrak{H}[w_f]$ with $\mathfrak{H}[w]$ harmonic), $P\Lambda=\Lambda$, i.e. $\Lambda w_f$ has zero mean. It follows, by a density argument, that the equation satisfied by $w_f$ can be written as
    \begin{align}\label{app_1_prop_regularity_II}
        c_{\gamma_{2m}}\Lambda[w_f]=f-P[K_{\gamma_{2m}}[w_f]].
    \end{align}
    Next, we proceed with the bootstrap argument: let $d=N-1$ be the dimension of $\partial \Omega$
    \begin{itemize}
        \item \textbf{\underline{Step 1: $w_f\in W^{1,p}(\partial \Omega)$ for every $p>1$}:} by standard Sobolev embedding
        \begin{align}
            W^{2,2}(\partial \Omega)\hookrightarrow W^{1,p_0}(\partial \Omega)
        \end{align}
        for
        \begin{align}
            p_0=\begin{cases}
                \textnormal{arbitrary} & \textnormal{if}\ d\leq 2\\ \frac{2d}{d-2} & \textnormal{if}\ d>2
            \end{cases}
        \end{align}
        and, hence, $p_0>2$. By \eqref{app_0_prop_regularity_II} we have $K_{\gamma_{2m}}[w_f]\in W^{1,p_0}(\partial \Omega)$ and since $f\in C^{1,\alpha}(\partial \Omega)$, by \eqref{app_1_prop_regularity_II} we get 
        \begin{align}
            \Lambda[w_f]\in W^{1,p_0}(\partial \Omega).
        \end{align}
        Thus, $\mathfrak{H}[w_f]$ satisfies
        \begin{align}
            \pder{\mathfrak{H}[w_f]}{\nu}=\Lambda[w_f]\in W^{1,p_0}(\partial \Omega)
        \end{align}
        implying, see \cite[Theorem 2.4.26, page 125]{Gr85}
        \begin{align}
            \mathfrak{H}[w_f]\in W^{2,p_0}(\Omega).
        \end{align}
        By \cite[Theorem 1.5.12, page 37]{Gr85}
        \begin{align}
            w_f=\mathfrak{H}[w_f]\Big|_{\partial \Omega}\in W^{2-\frac{1}{p_0},p_0}(\partial \Omega).
        \end{align}
        Moreover, by applying \cite[Page 27]{Gr85} on a finite cover of $\partial \Omega$ and using a partition of unity, we get
        \begin{align}
            W^{2-\frac{1}{p_0},p_0}(\partial \Omega)\hookrightarrow W^{1,p_1}(\partial \Omega) \quad \textnormal{for}\ \frac{1}{p_1}=\frac{1}{p_0}+\frac{1}{dp_0}-\frac{1}{d}
        \end{align}
        and hence
        \begin{align}
            w_f \in W^{1,p_1} \quad \textnormal{for a certain}\ p_1>p_0.
        \end{align}
        If in addition $\frac{1}{p_0}+\frac{1}{dp_0}-\frac{1}{d}<0$, then $w_f\in W^{1,p}$ for every $p<+\infty$. Otherwise, we iterate, getting
        \begin{align}
            w_f \in W^{1,p_k}
            \leadsto w_f\in W^{1,p_{k+1}} \quad \textnormal{for}\ \frac{1}{p_{k+1}}=\max\left\{0,\frac{1}{p_k}+\frac{1}{dp_{k}}-\frac{1}{d}\right\}.
        \end{align}
        Since $\frac{1}{p_k}$ converges to $0$ in finite steps, we get $w_f\in W^{1,p}(\partial \Omega)$ for every $p<+\infty$.

        \item \textbf{\underline{Step 2: $w_f\in C^{1,\alpha}(\partial \Omega)$}:} since $w_f\in W^{1,p}(\partial \Omega)$ for every $p<+\infty$, by Sobolev embedding (see \cite[Theorem 7.26]{Gt77})
        \begin{align}
            w_f\in C^{0,\beta}(\partial \Omega) \quad \forall 0<\beta<1.
        \end{align}
        By \eqref{app_0_prop_regularity_II} and \eqref{app_1_prop_regularity_II}, since $f\in C^{1,\alpha}$,
        \begin{align}
            \Lambda[w_f]\in C^{0,\beta}(\partial \Omega) \quad \forall 0<\beta <1.
        \end{align}
        Hence, $\pder{\mathfrak{H}[w_f]}{\nu}=\lambda[w_f]\in C^{0,\alpha}(\partial \Omega)$, getting, by standard elliptic regularity,
        \begin{align}
            \mathfrak{H}[w_f]\in C^{1,\alpha}(\overline{\Omega})
        \end{align}
        and hence
        \begin{align}
            w_f=\mathfrak{H}[w_f]\Big|_{\partial \Omega} \in C^{1,\alpha}(\partial \Omega).
        \end{align}

         \item \textbf{\underline{Step 3: $w_f\in C^{2,\alpha}(\partial \Omega)$}:} by \eqref{app_0_prop_regularity_II} and \eqref{app_1_prop_regularity_II}, since $f\in C^{1,\alpha}(\partial \Omega)$,
         \begin{align}
             \Lambda[w_f]\in C^{1,\alpha}(\partial \Omega)
         \end{align}
         and hence, as before,
         \begin{align}
             \mathfrak{H}[w_f]\in C^{2,\alpha}(\overline{\Omega})
         \end{align}
         and thus
         \begin{align}
             w_f\in C^{2,\alpha}(\partial \Omega).
         \end{align}
    \end{itemize}

    It remains to prove that $w_f\in S_2$. Set $Y_{2m}:=\{f\in S_1:P_{2m}f=0\}$. By Proposition \ref{Prop_functional_properties}, the inverse of
    \begin{align}
        \mathbb M_{\gamma_{2m}}:W_{2m}^2\longrightarrow W_{2m}^1
    \end{align}
    is bounded. The bootstrap established above shows that this inverse maps $Y_{2m}\to C^{2,\alpha}(\partial\Omega)$. Its graph is closed as a map from $Y_{2m}$, endowed with the $C^{1,\alpha}$ norm, to $C^{2,\alpha}(\partial\Omega)$: indeed, convergence in $C^{1,\alpha}$ implies convergence in $\mathcal{H}^1$, while convergence in $C^{2,\alpha}$ implies convergence in $\mathcal{H}^2$, and the inverse in Proposition \ref{Prop_functional_properties} is continuous from $\mathcal{H}^1$ to $\mathcal{H}^2$. The closed graph theorem therefore yields
    \begin{align}
        \norm{w_f}{C^{2,\alpha}(\partial \Omega)}\leq C \norm{f}{C^{1,\alpha}(\partial \Omega)} \quad \forall f \in Y_{2m}.
    \end{align}
    Choose finite spherical-harmonic sums $f_n\in Y_{2m}$ converging to $f$ in $C^{1,\alpha}$. Since the operator is diagonal on spherical harmonics and its eigenvalues are nonzero in all degrees other than $2m$, the corresponding solutions $w_n=\mathbb M_{\gamma_{2m}}^{-1}f_n$ are finite spherical-harmonic sums. The previous estimate implies that $w_n$ converges to $w_f$ in $C^{2,\alpha}$. Hence $w_f$, being a $C^{2,\alpha}$-limit of finite spherical-harmonic sums, belongs to $S_2$. The claim follows.
\end{proof}

\bibliographystyle{abbrv}
\bibliography{References}
\end{document}